\let\ORIlabel\label
\let\ORIrefstepcounter\refstepcounter
\AddToHook{package/hyperref/before}{%
  \let\label\ORIlabel
  \let\refstepcounter\ORIrefstepcounter}

\documentclass[onefignum,onetabnum]{siamart251216} 

\ifpdf
\hypersetup{
  pdftitle={A Boundary Integral Equation Formulation for Generalized Impedance Boundary Conditions in 3D},
  pdfauthor={J. Linden, T. Askham, and J.G. Hoskins}
}
\fi

\usepackage[utf8]{inputenc}
\usepackage{latexsym}
\usepackage{amssymb}
\usepackage{amsmath}
\usepackage{amsfonts}
\usepackage{soul, color}
\usepackage{dsfont}
\usepackage{verbatim}
\usepackage{graphicx}
\usepackage{graphics}
\usepackage{enumerate}
\usepackage{url}
\usepackage{mathtools}
\usepackage{comment}
\usepackage{bbm}
\usepackage{hyperref}
\usepackage{relsize}
\usepackage{mathrsfs}
\usepackage{textcomp}
\usepackage[numbers]{natbib}
\usepackage{subcaption}

\usepackage[shortcuts]{extdash}

\usepackage[capitalize]{cleveref}
\usepackage[title]{appendix}

\crefname{equation}{}{}

\def\ev{{\mathrm{e}}}

\def\veps{{\varepsilon}}
\def\lb{{\Delta_\Gamma}}

\def\del{{\partial}}

\def\L{{\mathcal{L}}}

\newcommand\tosp[2]{{{#2},{#1}}}

\def\sS{{{S}}} 
\def\sD{{{D}}}
\def\sQ{{{Q}}}
\def\bS{{\mathcal{S}}} 
\def\bD{{\mathcal{D}}}

\def\sgn{{\mathrm{sgn}}}

\theoremstyle{remark}
\newtheorem*{remark}{Remark}

\title{A Boundary Integral Equation Formulation for Generalized Impedance Boundary Conditions in 3D}
\date{}
\author{Jacob Linden\thanks{Computational and Applied Mathematics, University of Chicago, Chicago, IL (\email{jacoblinden@uchicago.edu}).}%
\and Travis Askham\thanks{Department of Mathematical Sciences, New Jersey Institute of Technology, Newark, NJ (\email{askham@njit.edu}).}%
\and Jeremy G. Hoskins\thanks{Computational and Applied Mathematics, University of Chicago, Chicago, IL and NSF-Simons National Institute for Theory and Mathematics in Biology, Chicago, IL (\email{jeremyhoskins@uchicago.edu}).}}

\begin{document}

\maketitle

\begin{abstract}
Generalized impedance boundary conditions (GIBCs) provide an accurate approximation for a variety of physical phenomena associated with thin coatings and boundary layer effects. In this paper, we present a novel boundary integral equation method for solving 3D Helmholtz problems with a GIBC. Our approach uses a combined field representation for the solution, which, together with an analytic preconditioner, yields an invertible, second-kind integral equation. We analyze and provide numerical examples that demonstrate the moderate growth of the condition number of the integral equation, both in a physically-motivated high frequency limit and in the thin boundary layer limit at fixed frequency. Using a standard collocation discretization, we obtain high order convergence in the solution. For large problems, the computations can be accelerated using existing algorithms such as the fast multipole method. We demonstrate the conditioning and performance of our method through several numerical examples. 
\end{abstract}



\allowdisplaybreaks

\section{Introduction}

In this work we study the following Helmholtz boundary value problem in three dimensions:
\begin{equation}\label{eq:pde}
    \begin{cases}
        \Delta u+k^2u=0 & \textrm{in }\Omega^c, \\
        c_1\lb u + c_2u + \del_\nu u = f & \textrm{on }\Gamma, \\
        x\cdot\nabla u(x) - ik|x|u(x) = o\left(1\right), & |x|\to\infty,
    \end{cases}
\end{equation}
where $c_1,c_2\in\mathbb{C}$ are constants, $\del_\nu$ denotes the outward normal derivative, and $\lb$ denotes the Laplace-Beltrami operator. These boundary conditions are a type of generalized impedance boundary condition (GIBC)~\cite{antoine2001high,ammari1999generalized,shumpert2000impedance,cakoni2013integral}, also known as a \emph{Wentzell} boundary condition~\cite{venttsel_boundary_1959,coclite_role_2009}.
GIBCs frequently arise in asymptotic expansions of problems with thin layer effects. Such problems appear in a variety of applications, for instance in viscothermal acoustics \cite{berggren_acoustic_2018}, acoustic thin coatings \cite{Kateb2016GeneralizedIB}, ultrasonics \cite{shumpert2000impedance}, strongly absorbing obstacles \cite{antoine2001high,haddar2005generalized}, perfect electric conductors with thin dielectric coatings \cite{bendali_effect_1996,aslanyurek2011generalized}, and imperfect conductors \cite{durufle_higher_2006}. 

The Laplace-Beltrami operator appearing in the GIBC presents a challenge for standard numerical methods. Discretizing this accurately requires a relatively high order representation of the geometry
and the solution. Typical approaches 
tend to fall into one of two categories: finite element methods (FEMs) and boundary integral equation (BIE) methods. FEM approaches to GIBCs~\cite{haddar2005generalized,aslanyurek2011generalized,berggren_acoustic_2018,cops_estimation_2020,schmidt_impedance_2022,caubet2024ventcel} require using high-order elements near boundaries, meshing and discretizing the volume, and applying perfectly matched layers (PMLs) or other artificial truncations for exterior problems. Boundary integral equation methods represent the solution as a weighted integral of the outgoing Green's function and its derivatives on the boundary. Representations of this kind automatically satisfy the Helmholtz equation and the radiation condition in \eqref{eq:pde}. In the case of generalized impedance boundary conditions, the naive BIE approach leads to a hypersingular integral equation (HSIE) supported on the boundary $\Gamma.$

Existing BIE approaches involve discretizing these HSIEs directly \cite{kress_integral_2018,andersen_validity_2023,paltorp_reduced_2024}. 
The hypersingular integral operators that appear in these equations require specialized quadrature techniques and lead to linear systems that are ill-conditioned under mesh refinement. In \cite{linden_boundary_2026}, the authors developed an alternative approach based on a {\it surface PDE preconditioner} which transforms the integro-differential equation into a second-kind integral equation (SKIE). This approach extends naturally to mixed boundary value problems, such as those arising in domain decomposition. One key component is a cancellation that occurs in the kernel of the double layer, which happens only in 2D. This preconditioner also involves solving a surface PDE, which becomes more involved in 3D.

In the present work, we use as our starting point the representation of \cite{kress_integral_2018}, which gives an invertible HSIE in 2D. We then develop a family of analytic preconditioners for this system in 3D, which yield invertible second-kind integral equations. To the best of our knowledge, this represents the first SKIE formulation for GIBCs in 3D. A central part of our analysis is invoking suitable Calder\'{o}n identities involving compositions of integral operators. Related {\it Calder\'{o}n preconditioners} have been used in other settings, including \cite{colton_integral_2013,HsiaoWendland2021,bruno2012regularized,oneil_second-kind_2018}. Using our SKIE formulation, we have implemented a high order accurate solver for the GIBC problem in the BIE toolbox fmm3dBIE\cite{askham_fmm3dbie_2024}. Our numerical examples demonstrate the geometric flexibility and high order accuracy of our approach. We also derive asymptotics for the condition number of the integral equation under certain assumptions on the parameters $c_1$ and $c_2$, which hold, for example, in the setting of viscothermal acoustics. While the present paper is focused on second order, constant coefficient GIBCs, our approach extends naturally to problems with variable coefficient and higher order GIBCs.

\section{Background}

\subsection{Exterior generalized impedance problems}

Consider a bounded domain $\Omega\subset\mathbb{R}^3$ with smooth boundary $\Gamma=\del\Omega$. In the sequel we will assume that the complement $\Omega^c=\mathbb{R}^3\backslash\overline{\Omega}$ is connected. The constants in \eqref{eq:pde} are assumed to satisfy the constraints $\Im c_1\leq 0$, $\Im c_2\geq 0$, and $c_1\neq0$. Under these constraints, solutions to \eqref{eq:pde} are unique, and exist provided that the boundary data is sufficiently smooth. Versions of this result exist in \cite{bourgeois_identification_2010,bourgeois_stable_2011}.

\subsection{Layer potentials}

In this section we define certain {\it layer potentials} used in the construction of our SKIE and summarize their analytical properties. The {\it outgoing Green's function} for the Helmholtz equation in three dimensions is
\begin{equation}
    G_k(x,y) = \frac{1}{4\pi}\frac{\ev^{ik|x-y|}}{|x-y|}
\end{equation}
and satisfies the distributional PDE
\begin{equation}
    \Delta_xG_k(x,y)+k^2G_k(x,y) = -\delta(x-y)
\end{equation}
together with the Sommerfeld radiation condition. Substituting $k=0$ gives the Green's function for the Laplace equation. The single layer and double layer potentials (respectively) are defined for $x\notin\Gamma$ as 
\begin{align}
    \bS_k[\sigma](x) &= \int_\Gamma G_k(x,y)\sigma(y)\,{\rm d}S(y),\label{eq:slp} \\
    \bD_k[\sigma](x) &= \int_\Gamma \left[\del_{\nu_y}G_k(x,y)\right]\sigma(y)\,{\rm d}S(y),\label{eq:dlp}
\end{align}
where ${\rm d}S$ denotes the area element. For any $\sigma\in L^2(\Gamma)$ the above automatically satisfy the Helmholtz equation in $\mathbb{R}^3\backslash\Gamma$. The on-surface single layer and double layer potentials, which we denote by $\sS_k[\sigma]$ and $\sD_k[\sigma]$, are given by the integrals in \eqref{eq:slp} and \eqref{eq:dlp} for $x\in\Gamma$. The on-surface normal derivatives of the layer potentials are defined for $x\in\Gamma$ by
\begin{align}
    \sS'_k[\sigma](x) &= \int_\Gamma \left[\partial_{\nu_x}G_k(x,y)\right]\sigma(y)\,{\rm d}S(y),\label{eq:S'} \\ 
    \sD'_k[\sigma](x) &= \int_\Gamma \left[\partial_{\nu_x}\partial_{\nu_y}G_k(x,y)\right]\sigma(y)\,{\rm d}S(y),\label{eq:D'}
\end{align}
where in the latter integral it is assumed that $\sigma\in H^1(\Gamma)$. The kernel $\partial_{\nu_x}\partial_{\nu_y}G_k(x,y)$ appearing in $\sD'_k$ is not integrable in $y$; the integral in \eqref{eq:D'} is to be interpreted in the Hadamard finite part sense \cite{colton_integral_2013}. The notation $\sS_k''$ will be used for the operator whose kernel is defined by two normal derivatives of $G_k$ in the $x$ variable, and this operator is defined in a similar sense. The 
notation $\sQ_k$ will be used for the operator whose kernel has two normal derivatives in the $y$ variable, which is the formal transpose of $\sS_k''$, and is sometimes referred to as the (on-surface) quadruple layer potential (see, for example, \cite{kolm_quadruple_2003}). 

For $x\in\Gamma$, the operators $\sD_k$ and $\sS'_k$ satisfy the following standard jump relations: 
\begin{align}
    \lim_{h\to 0} \bD_k[\sigma](x\pm h\nu_x) &= \pm\frac{\sigma(x)}{2}+\sD_k[\sigma](x),\label{eq:Djump} \\
    \lim_{h\to 0} \nu_x\cdot\nabla \bS_k[\sigma](x\pm h\nu_x) &= \mp\frac{\sigma(x)}{2}+\sS'_k[\sigma](x).\label{eq:S'jump}
\end{align}
The operators $\sS_k$ and $\sD'_k$ are continuous across $\Gamma$:
\begin{align}
    \lim_{h\to 0} \bS_k[\sigma](x\pm h\nu_x) &= \sS_k[\sigma](x),\label{eq:Scont} \\
    \lim_{h\to 0} \nu_x\cdot\nabla \bD_k[\sigma](x\pm h\nu_x) &= \sD'_k[\sigma](x).\label{eq:D'cont}
\end{align}
The above definitions and identities are adapted to $k=0$ by replacing $G_k$ with $G_0$. We note that $\sS_k$ and $\sD_k'$ have non-trivial kernel when $k^2$ is an eigenvalue of the interior Laplacian with suitable boundary conditions \cite{colton_integral_2013,nedelec_acoustic_2001}. These eigenvalues are discrete, but become increasingly dense for large $k$. On the other hand, the modified Helmholtz single layer $\sS_{ik}$ is injective for $k\geq 0$.

The following mapping properties of the layer potentials are useful in the analysis of our SKIE.
\begin{lemma}[{\cite{kirsch_surface_1989}}]\label{lem:lpmap}
    Suppose that $\Gamma$ is smooth. Then for $m\in\mathbb{N}_0$, the operators $\sS_k$, $\sD_k$, and $\sS'_k$ are bounded from $H^m(\Gamma)$ to $H^{m+1}(\Gamma)$.
\end{lemma}
Additionally, appropriate linear combinations of hypersingular operators can yield compact operators. From standard results on weakly singular operators (see, for example, \cite{Punchin1988WeaklySI}), we have the following lemma:
\begin{lemma}\label{lem:T-Dbdd}
    The operators $(\sQ_{ik}+\sD_{ik}')$ and $(\sD_k'-\sD_{ik}')$ are compact on $H^m(\Gamma)$ for all $m\in\mathbb{N}\cup\{0\}$.
\end{lemma}

As part of the construction of our SKIE, it will be convenient to define the following two families of operators, indexed by $\alpha \in \mathbb{C},$
\begin{align}
    M_k &= \sS_k+\alpha\left(\frac{I}{2}+\sD_k\right) \\
    N_k &= -\frac{I}{2}+\sS_k'+\alpha\sD_k'.
\end{align}
Note that $M_k:H^m(\Gamma)\to H^m(\Gamma)$ and $N_k:H^{m+1}(\Gamma)\to H^m(\Gamma)$. The following lemma establishes their injectivity.
\begin{lemma}\label{lem:MNinj}
    The operators $M_k$ and $N_k$ are injective for $\alpha\not\in\mathbb{R}$.
\end{lemma}
\begin{proof}
    In Theorem~3.11 of \cite{colton_inverse_2013} injectivity of $M_k$ is stated and proven for $\alpha\in i\mathbb{R}$. In fact, their proof only uses $\alpha\not\in\mathbb{R}$. Thus $M_k$ is injective, and since it is second-kind, invertible. Now suppose $N_k[\sigma_C]=0$. Then $u_C$ solves the homogeneous exterior Neumann problem, so $u_C\equiv 0$. In particular its Dirichlet data is zero, so $M_k[\sigma_C]=0$. Thus $\sigma_C=0$, as desired.
\end{proof}

Finally, the following Calder\'{o}n identity will be used repeatedly in our analysis.
\begin{lemma}For $k\in\mathbb{C}$ (\cite{nedelec_acoustic_2001}),
\begin{equation}\label{eq:cald}
        \sS_k\sD_k'[\sigma]=\left(-\frac{I}{4}+\sD_k^2\right)[\sigma].
\end{equation}
\end{lemma}

\section{Integral equation formulation}\label{sec:ieform}

In this section we outline our approach to reduce the PDE \eqref{eq:pde} to an invertible SKIE. 

\subsection{Preliminaries}

For $h\neq 0$, we define
\begin{equation} 
\Gamma_h = \{x+h\nu(x):x\in\Gamma\}. 
\end{equation}
Here $h$ is required to be small enough that $\Gamma_h$ does not self-intersect. We define the operators
\begin{align}
    (\bS_k)_{\tosp{\Gamma}{\Gamma_h}}&:L^2(\Gamma)\to L^2(\Gamma_h), \\
    (\bD_k)_{\tosp{\Gamma}{\Gamma_h}}&:L^2(\Gamma)\to L^2(\Gamma_h),
\end{align}
as the restriction to $\Gamma_h$ of the usual layer potentials for densities on $\Gamma$. The limits in the following lemmata are to be interpreted in the $L^2$ sense. We require the following lemma, analogous to Lemma 3.1 in \cite{linden_boundary_2026}:
\begin{lemma}\label{lem:lbS} Suppose that $\Gamma$ is a smooth manifold and $\sigma \in H^1(\Gamma)$. Let $H:\Gamma\to\mathbb{R}$ denote the mean curvature. Then
\begin{equation}\label{eq:lbS} \lim_{h\to0}\Delta_{\Gamma_h} (\bS_k)_{\tosp{\Gamma}{\Gamma_h}}[\sigma] = \lb \sS_k [\sigma] = -k^2 \sS_k[\sigma] -2H \sS_k'[\sigma] - \sS_k''[\sigma]. \end{equation}
\end{lemma}
\begin{proof}
    The proof is a straightforward consequence of the statement for $k=0$, which is shown in \cite{oneil_second-kind_2018}. A similar statement is also proven in \cite{epstein_debye_2010}.
\end{proof}
Taking the transpose of the second equality in \eqref{eq:lbS}, we have
\begin{corollary}\label{cor:Slb} Suppose that $\Gamma$ is a smooth manifold and $\sigma \in H^1(\Gamma)$. Then
\begin{equation}  \sS_k [\lb \sigma] = -k^2 \sS_k[\sigma] -2 \sD_k[H \sigma] - \sQ_k[\sigma]. \end{equation}
\end{corollary}
The following lemma is needed to understand the effect of imposing a GIBC on a double layer potential.
\begin{lemma}\label{lem:lbDlim}
    Suppose that $\Gamma$ is a smooth surface and $\sigma\in H^2(\Gamma)$. Then
    \begin{equation}\label{eq:lbDlim} \lim_{h\to0^\pm} \Delta_{\Gamma_h} (\bD_k)_{\tosp{\Gamma}{\Gamma_h}}[\sigma] = \lb \lim_{h\to0^\pm}(\bD_k)_{\tosp{\Gamma}{\Gamma_h}} [\sigma] = \lb\left(\pm\frac{1}{2}I+\sD_k\right)[\sigma]. \end{equation}
\end{lemma}
\begin{proof}
    The proof is given in Appendix~\ref{sec:appA}.
\end{proof}

\subsection{The combined representation}
\label{sec:combinedrep}

In \cite{kress_integral_2018}, a standard combined field representation is used to obtain an HSIE. In particular, for any $\alpha\in\mathbb{C}$ one represents the solution as
\begin{equation}\label{eq:noresrep}
    u_C = (\bS_k+\alpha \bD_k)[\sigma_C].
\end{equation}
Supposing that $\sigma_C\in H^2(\Gamma)$, substituting the representation \eqref{eq:noresrep} into the GIBC and applying Lemma~\ref{lem:lbS} and Lemma~\ref{lem:lbDlim}, one obtains
\begin{equation}\label{eq:ide}
    \big[ (c_1\lb+c_2I)M_k+N_k \big][\sigma_C] = f.
\end{equation}
In this paper we propose analytically left-preconditioning \eqref{eq:ide} with the operator $\sS_{ik}^2,$ using the Calder\'{o}n identity \eqref{eq:cald} to simplify the resulting equation and remove hypersingular operators.
\begin{remark}
    To obtain an invertible SKIE it in fact suffices to precondition with $\sS_\beta^2$ for any $\beta\in\{\Im z>0\}\cup \{0\}$. We will see in Section~\ref{sec:hifreq} that our choice of $\beta=ik$ yields favorable scaling in $k$ for the condition number of the system and good performance empirically. This fact has been observed in \cite{bruno2012regularized,galkowski_high-frequency_2022}. 
\end{remark}
In Theorem~\ref{thm:inteqcomb}, we show that this preconditioning yields an SKIE.

\begin{theorem}\label{thm:inteqcomb}
    Suppose that $\Gamma$ is a smooth surface, $\sigma_C \in H^2(\Gamma)$, and $\alpha\neq0$. After left preconditioning with $\sS_{ik}^2,$ the representation \eqref{eq:noresrep} evaluated in the GIBC yields the SKIE 
    \begin{align}\label{eq:inteqcomb}
    &\Bigg[\left(c_1B+c_2\sS_{ik}^2\right)M_k+\sS_{ik}^2\left(-\frac{I}{2}+\sS_k'\right)\\&\qquad\qquad\qquad\qquad+\alpha\sS_{ik}\left(\sS_{ik}(\sD_k'-\sD_{ik}')-\frac{I}{4}+\sD_{ik}^2\right)\Bigg][\sigma_C] = \sS_{ik}^2 f,\nonumber
\end{align}
where 
\begin{equation}
    B = -\frac{I}{4}+\sD_{ik}^2-\sS_{ik}(\sQ_{ik}+\sD_{ik}')-2\sS_{ik}\sD_{ik}H+k^2\sS_{ik}^2.
\end{equation}
    Moreover, the operator on the left-hand side of \eqref{eq:inteqcomb} is a Fredholm integral operator of the second kind on $L^2(\Gamma)$.
\end{theorem}
\begin{proof}
    We start with the first claim. By Lemma~\ref{lem:lbS} and Lemma~\ref{lem:lbDlim}, evaluating $u_C$ in the GIBC yields \eqref{eq:ide}. We now apply $\sS_{ik}^2$ to \eqref{eq:ide}. From Corollary~\ref{cor:Slb}, we have 
    \begin{equation}
        \sS_{ik}^2 \lb = k^2\sS_{ik}^2-2 \sS_{ik} \sD_{ik} H - \sS_{ik} \sQ_{ik} \; . 
    \end{equation}
    The composition of the single layer and quadruple layer potential is a compact perturbation of $I/4$; an explicit
    formula can be derived using the Calder\'{o}n identity from \eqref{eq:cald} for the case $k=0$:
     \begin{equation}
     \sS_{ik} \sQ_{ik} = \sS_{ik}(\sQ_{ik}+\sD_{ik}') - \sS_{ik} \sD_{ik}' = \frac{1}{4} I - \sD_{ik}^2 + \sS_{ik}(\sQ_{ik}+\sD_{ik}') \; .
     \end{equation}
    Combining these results gives the 
    first term in \cref{eq:inteqcomb}.
    To obtain the second term, the Calder\'{o}n identity from \eqref{eq:cald} is used again for the composition
    $\sS_{ik}\sD_k' = \sS_{ik} \sD_{ik}' + \sS_{ik}(\sD_k'-\sD_{ik}')$. 

    Next, we show that the operator in \eqref{eq:inteqcomb} is second kind on $L^2(\Gamma)$. This operator consists of a scaled identity term and several operators involving
    only $\sS_k$, $\sS_{ik}$, $\sD_k$, $\sD_{ik}$, and their compositions, all of which are compact on $L^2(\Gamma)$. The operators $\sD_k'-\sD_{ik}'$ 
    and $\sQ_{ik}+\sD_{ik}'$ have kernels that are weakly singular owing to cancellations
    between the singular terms and are thus compact on $L^2(\Gamma)$ \cite{Punchin1988WeaklySI}. Combining these results, we see that the operator
    on the left-hand side is a Fredholm integral operator of the second kind on $L^2(\Gamma)$.
\end{proof}
The invertibility of \eqref{eq:inteqcomb} is established in Theorem~\ref{thm:ieeu}.

For ease of exposition, we define the integral operator
\begin{multline}\label{eq:Kdef}
    K=\frac{\alpha}{2}\left(c_1\sD_{ik}^2-c_1\sS_{ik}(\sQ_{ik}+\sD_{ik}')-2c_1\sS_{ik}\sD_{ik}H+c_1k^2\sS_{ik}^2+c_2\sS_{ik}^2\right)\\
    +\left(c_1B+c_2\sS_{ik}^2\right)\left(\sS_k+\alpha \sD_k\right)\\+\sS_{ik}^2\left(-\frac{I}{2}+\sS_k'\right)+\alpha\sS_{ik}\left(\sS_{ik}(\sD_k'-\sD_{ik}')-\frac{I}{4}+\sD_{ik}^2\right),
\end{multline}
so that \eqref{eq:inteqcomb} becomes 
\begin{equation}\label{eq:inteqcombred}
    \left ( -\frac{c_1\alpha}{8}I+K \right ) \sigma_C =\sS_{ik}^2 f.
\end{equation}

\begin{remark}
    In a similar vein, it is easily shown that analytically preconditioning on the right with $\sS_{ik}^2,$ i.e. considering a representation $u=(\bS_k + \alpha \bD_k) \sS_{ik}^2\sigma,$ also yields an invertible SKIE. However, a minor numerical obstruction appears in this case, namely the efficient and
    accurate evaluation of $\sD_k''$, and so we focus on the left preconditioner.
\end{remark}

\subsection{Regularity, existence, and uniqueness of solutions of the integral equation}\label{sec:regexun}

In this section we show that \eqref{eq:inteqcombred} has unique solutions, and that the density is two orders smoother than the boundary data.
\begin{lemma}\label{lem:bootstrap}
    For any $m\in\mathbb{N}_0$, suppose in \eqref{eq:inteqcombred} that $f\in H^m(\Gamma)$ and $\sigma_C\in L^2(\Gamma)$ solves \cref{eq:inteqcombred}. Then $\sigma_C\in H^{m+2}(\Gamma)$.
\end{lemma}
\begin{proof}
    By Lemma~\eqref{lem:lpmap} and Lemma~\eqref{lem:T-Dbdd}, we have that $K:H^m(\Gamma)\to H^{m+1}(\Gamma)$. The right-hand side is $\sS_{ik}^2 f\in H^{m+2}(\Gamma)$. A standard bootstrapping argument yields the claim.
\end{proof}
\begin{remark}
    A consequence of this is that $f\in C^\infty(\Gamma)$ and $\sigma_C\in L^2(\Gamma)$ implies $\sigma_C\in C^\infty(\Gamma)$. Smooth boundary data is common, for example, in scattering problems.
\end{remark}

Combining Lemma~\ref{lem:bootstrap} with Lemmata \ref{lem:lbS} and \ref{lem:lbDlim}, A consequence of this is that, for $f\in L^2(\Gamma)$, any solution $\sigma_C$ is 
sufficiently regular that $u_C$ defined via \cref{eq:noresrep} is a solution of the
original boundary value problem \cref{eq:pde}. Moreover, we have that the integral equation
is invertible if $\Im(\alpha)\ne 0$, where $\alpha$ denotes the combined field parameter in \eqref{eq:noresrep}:
\begin{theorem}\label{thm:ieeu}
    Assume $\Im(\alpha)\ne 0$ in \eqref{eq:noresrep}. For every $f\in L^2(\Gamma)$ and all $k\in\mathbb{R}_+$, there exists a unique $\sigma_C\in L^2(\Gamma)$ solving  \eqref{eq:inteqcombred}.
\end{theorem}
\begin{proof}
    Suppose that $f\equiv 0$, so that $\sigma_C$ is a solution of \cref{eq:inteqcomb} with zero right
    hand side. Applying Lemma~\ref{lem:bootstrap}, we have that $\sigma_C \in C^\infty(\Gamma)$. For $u_C$ as in \cref{eq:noresrep},
    by Lemma~\ref{lem:lbS} and Lemma~\ref{lem:lbDlim}, we have that $u_C$ is a solution of the original boundary value problem \cref{eq:pde}. By uniqueness, 
    $u_C\equiv 0$ if $f\equiv 0$. Taking the Dirichlet data of $u_C$ gives $M_k[\sigma_C]=0$. By Lemma~\ref{lem:MNinj}, this implies that $\sigma_C=0$. This proves uniqueness. This also shows that the operator in \eqref{eq:inteqcomb} has trivial kernel. Since the operator is second-kind on $L^2(\Gamma)$,
    it also has trivial cokernel.
\end{proof}

\section{Asymptotic behavior of the representation}\label{sec:abl}

Here we consider the behavior of the integral equations derived above which arises naturally in modeling viscothermal effects in acoustic applications. There are two small parameters, $\delta_V$ and $\delta_T$, which denote the viscous and thermal boundary layer thicknesses. The coefficients of the resulting GIBC, derived in \cite{berggren_acoustic_2018}, satisfy $c_1 \propto \delta_V$ and $c_2 \propto \delta_Tk^2$, where $\arg c_1\neq \pi$. In Section~\ref{sec:dto0}, we bound the growth of condition number for the integral equation \eqref{eq:inteqcombred}
in the limit $\delta_V,\delta_T\to0$. In Section~\ref{sec:hifreq} we give a lower bound on the growth of the condition number as $k\to\infty$, with appropriate assumptions on the asymptotics of $\delta_V$ and $\delta_T$ in $k$.

\subsection{Preliminaries}

Let $\L_C$ denote the integral operator in \eqref{eq:inteqcombred}, i.e. 
\begin{equation}\label{eq:LC}
\L_C = c_1BM_k + c_2\sS_{ik}^2 M_k + \sS_{ik}^2N_k.
\end{equation}
The following lemma is helpful in obtaining a lower bound on the condition number. 
\begin{lemma}\label{lem:invbdbelow}
    Suppose $K$ is a compact operator on an infinite-dimensional complex Banach space. Then for all $\veps>0$,
    \begin{equation}
        \left\lVert(\veps I+K)^{-1}\right\rVert\geq \frac{1}{\veps},
    \end{equation}
    whenever the inverse is defined.
\end{lemma}
\begin{proof}
    Since $0\in\mathrm{spec}(K)$, we have $\veps\in\mathrm{spec}(\veps I+K)$. This implies $\veps^{-1}\in\mathrm{spec}((\veps I+K)^{-1})$. Thus
    \begin{equation}
        \left\lVert (\veps I+K)^{-1}\right\rVert \geq \mathrm{specrad}\left((\veps I+K)^{-1}\right) \geq \frac{1}{\veps}.
    \end{equation}
\end{proof}
Results of this type can be found, for example, in \cite{lax_functional_2002}.

\subsection{Bounds on condition number as $\delta_V,\delta_T\to0$}\label{sec:dto0}

The norms and condition numbers below will be $L^2(\Gamma)$ unless otherwise stated. In what follows we assume that $\alpha\not\in\mathbb{R}$ and $k$ are fixed, $c_1\propto \delta_V$, and $c_2\propto \delta_T$.
\begin{lemma}\label{lem:nukaplower}
    As $\delta_V,\delta_T\to 0$,
    \begin{equation}
        \mathrm{cond}(\L_C)\geq \frac{C}{\delta_V}.
    \end{equation}
\end{lemma}
\begin{proof}
    It is easy to see that $\lVert \L_C\rVert$ is bounded below independently of $\delta_V$ and $\delta_T$. From \eqref{eq:inteqcombred}, we see that $\L_C$ may be written as a compact perturbation of $-(c_1\alpha/8) I$. Moreover, $c_1$ is asymptotically $\delta_V$ and the combined compact
    terms have a norm that is $\Theta(1)$ as $\delta_V,\delta_T\to 0$. We may then apply Lemma~\ref{lem:invbdbelow}.
\end{proof}
\begin{theorem}
    As $\delta_V,\delta_T\to0$,
    \begin{equation}
        \mathrm{cond}(\L_C)=\Theta\left(\frac{1}{\delta_V}\right)
    \end{equation}
\end{theorem}
\begin{proof}
    The lower bound was shown in Lemma~\ref{lem:nukaplower}. The norm of $\L_C$ is easily shown to be upper bounded independently of $\delta_V$ and $\delta_T$, so we focus on bounding the inverse. It is a quick corollary of Lemma~\ref{lem:MNinj} that $\sS_{ik}N_k$ is an invertible second-kind operator. We factor the integral operator as
    \begin{multline}\label{eq:LCfactor}
        \L_C=\left(\sS_{ik}+\frac{c_1}{2}I\right)\bigg[I+c_1\left(\sS_{ik}+\frac{c_1}{2}I\right)^{-1}\left(BM_k(\sS_{ik}N_k)^{-1}-\frac12 I\right)\\
        +c_2\left(\sS_{ik}+\frac{c_1}{2}I\right)^{-1}\sS_{ik}^2M_k(\sS_{ik}N_k)^{-1}\bigg]\sS_{ik}N_k.
    \end{multline}
    Since $\sS_{ik}$ is a positive operator,
    \begin{align}
        \left\lVert \left(\sS_{ik}+\frac{c_1}{2}I \right)^{-1} \right\rVert &\leq \frac{2}{\mathrm{dist}(c_1,(-\infty,0])} \\
        &= \mathcal{O}\left(\frac{1}{\delta_V}\right).
    \end{align}
    It remains to show that the norm of the inverse of the bracketed factor is $\mathcal{O}(1)$. By Neumann series, it suffices to show that the second and third terms in the bracket are $o(1)$. We begin with the third term. Let $\theta_0=\pi-|\arg c_1|$. This is positive since we assume $\arg c_1\neq \pi$ in this section. We start by noting that
    \begin{align}
        \left\lVert \left(\sS_{ik}+\frac{c_1}{2}I\right)^{-1}\sS_{ik} \right\rVert &= \frac{1}{|c_1|} \left\lVert \left(\frac{1}{c_1}I+\frac{1}{2}\sS_{ik}^{-1}\right)^{-1} \right\rVert \\
        &\leq \frac{1}{|c_1|\mathrm{dist}\Big(c_1^{-1},(-\infty,0]\Big)} \\
        &\leq \frac{1}{\sin\theta_0}.\label{eq:s0+c1/2IinvS0}
    \end{align}
    Since $c_2\to0$, this gives that
    \begin{equation}
        \left\lVert c_2\left(\left(\sS_{ik}+\frac{c_1}{2}I\right)^{-1}\sS_{ik}\right)\sS_{ik}M_k(\sS_{ik}N_k)^{-1}\right\rVert = o(1).
    \end{equation}
    We now turn to the second term. Our strategy is to show that $BM_k(\sS_{ik}N_k)^{-1}-I/2$ maps $L^2(\Gamma)$ to $H^1(\Gamma)$, allowing us to pull out a factor of $\sS_{ik}$ and apply \eqref{eq:s0+c1/2IinvS0}. We have that $B+I/4:L^2(\Gamma)\to H^1(\Gamma)$, so it suffices to consider the identity part of $B$. We compute
    \begin{equation}
        \left(-\frac{I}{4}\right)M_k(\sS_{ik}N_k)^{-1}-\frac{1}{2} I = -\frac{\alpha}{8}(\sS_{ik}N_k)^{-1}-\frac{1}{2}I-\frac{I}{4}\left(S_k+\alpha D_k\right)(\sS_{ik}N_k)^{-1}.
    \end{equation}
    Since $\sS_{ik}N_k$ is second-kind and invertible, the latter term maps to $H^1(\Gamma)$. The rest of the right-hand side is written as
    \begin{align}
        -\frac{\alpha}{8}(\sS_{ik}N_k)^{-1}-\frac{1}{2}I = -\frac{\alpha}{8}(\sS_{ik}N_k)^{-1}\left(I+\frac{4}{\alpha}\sS_{ik}N_k\right). 
    \end{align}
    By a Calder\'{o}n identity, the identity part of $\sS_{ik}N_k$ is $-\alpha/4$, implying that the above maps into $H^1(\Gamma)$. Hence we write
    \begin{multline}
        c_1\left(\sS_{ik}+\frac{c_1}{2}I\right)^{-1}\left(BM_k(\sS_{ik}N_k)^{-1}-\frac12 I\right) = \\c_1\left(\sS_{ik}+\frac{c_1}{2}I\right)^{-1}\sS_{ik}\Bigg[\sS_{ik}^{-1}\bigg(BM_k(\sS_{ik}N_k)^{-1}-\frac12 I\bigg)\Bigg]
    \end{multline}
    The bracketed factor is bounded on $L^2(\Gamma)$, so applying \eqref{eq:s0+c1/2IinvS0} and using that $c_1\to0$, we have that the second term is $o(1)$. Hence the inverse of the bracketed term in \eqref{eq:LCfactor} is $\mathcal{O}(1)$. Thus $\L_C^{-1}$ is the product of three factors, two of which are $\mathcal{O}(1)$ and one of which is $\mathcal{O}(\delta_V^{-1})$, as desired.
\end{proof}

\subsection{Bounds on condition number as $k\to\infty$ and $\delta_V,\delta_T=o(1/k)$}\label{sec:hifreq}

Here we consider the asymptotics of the condition number as $k\to\infty$ while $\delta_V,\delta_T=o(1/k)$. In this case the assumptions of \cite{berggren_acoustic_2018}, that the wavelength and radius of curvature are far larger than the boundary layer thickness, are satisfied in the limit. 

In what follows we assume that $\alpha=\alpha(k)\not\in\mathbb{R}$. It is also necessary to assume relative separation between $\alpha$ and $-i/k$. For simplicity we will assume $\Im\alpha>0$. We bound the $L^2(\Gamma)$ condition number of $\L_C$ below, by bounding $\lVert \L_C\rVert$ and $\lVert\L_C^{-1}\rVert$ below in terms of $k$ and $\alpha$.
\begin{lemma}\label{lem:LCinvLB}
    \begin{equation}
        \lVert \L_C^{-1}\rVert\geq \frac{8}{|c_1\alpha|}.
    \end{equation}
\end{lemma}
\begin{proof}
    This is a direct consequence of Lemma~\ref{lem:invbdbelow}.
\end{proof}
\begin{lemma}\label{lem:LCLB}
    For $k\to\infty$ with $\delta_V,\delta_T=o(1/k)$, 
    \begin{equation}
        \lVert \L_C\rVert \gtrsim \frac{1+|\alpha|k}{k^2}.
    \end{equation}
\end{lemma}
\begin{proof}
    The proof is given in Appendix~\ref{sec:appB}.
\end{proof}
An immediate consequence of this and Lemma~\ref{lem:LCinvLB} is
\begin{theorem}\label{thm:condLB}
    For $k\to\infty$ with $\delta_V,\delta_T=o(1/k)$, 
    \begin{equation}
        \mathrm{cond}(\L_C) \gtrsim \frac{1}{k\delta_V}.
    \end{equation}
\end{theorem}
\begin{proof}
    By Lemma~\ref{lem:LCinvLB} and Lemma~\ref{lem:LCLB}, using $c_1\propto \delta_V$, the condition number is bounded as
    \begin{equation}
        \lVert \L_C\rVert\lVert\L_C^{-1}\rVert \gtrsim \frac{1}{k^2\delta_V}\left(\frac{1}{|\alpha|}+k\right).
    \end{equation}
\end{proof}
Since $\delta_V,\delta_T=o(k^{-1})$, we note the implication that the condition number of $\L_C$ must grow as $k\to\infty$. In Figure \ref{fig:cond_idk}, we demonstrate that this bound is sharp on the sphere when $\alpha\sim k^{-1}$. Even for $\alpha$ constant in $k$, numerics demonstrate that the upper bound on the growth of $\mathrm{cond}(\L_C)$ on the sphere is not much worse than the lower bound we prove here (Figure \ref{fig:cond_i}).

\section{Numerics}
Below we demonstrate the accuracy and flexibility of the method with several numerical examples.
We use the fmm3dBIE software package \cite{askham_fmm3dbie_2024} to discretize and solve the boundary integral equations. This package represents the surface of the geometry to high order using either curved rectangular patches with tensor product Gauss-Legendre/Chebyshev polynomials or triangular patches using Koornwinder polynomials. The latter use Vioreanu-Rokhlin nodes for interpolation \cite{vioreanu_spectra_2014}. In the examples below, we use triangular patches with degree 6 Vioreanu-Rokhlin nodes, and set the parameter $\alpha=i$ in the representation, unless otherwise specified. The weakly singular kernels appearing in the operators in \eqref{eq:inteqcomb} --- including the operators $\sQ_{ik}+\sD_{ik}'$ and 
$\sD_{ik}'-\sD_{k}'$, which are weakly singular owing to cancellations --- are integrated accurately using a combination of adaptive integration, generalized Gaussian quadrature \cite{bremer2012nystrom}, and interpolation to higher order nodes, as detailed in \cite{vico_fast_2020}. To solve the discretized
systems, fmm3dbie provides an iterative solution method using GMRES~\cite{saad1986gmres} and the fast multipole method~\cite{greengard_accelerating_1998,fmm3d,cheng1999fast} to accelerate the matrix-vector multiplications.  The scripts used to generate these examples are available online, see \cite{linden_matlab_2026}.

The choices of $c_1$ and $c_2$ that we use are inspired by viscothermal applications, see \cite{berggren_acoustic_2018}. In this case,
\begin{align}
    c_1 &= -\delta_V\frac{1+i}{2}, \\
    c_2 &= \delta_Tk^2(\gamma-1)\frac{1+i}{2},
\end{align}
where $\gamma=1.4$. We take representative values of $\delta_V=\delta_T=6.25\cdot 10^{-3}$ for the boundary layer thicknesses unless otherwise specified.

\begin{figure}[htbp]
    \centering
    \includegraphics[width=0.9\linewidth]{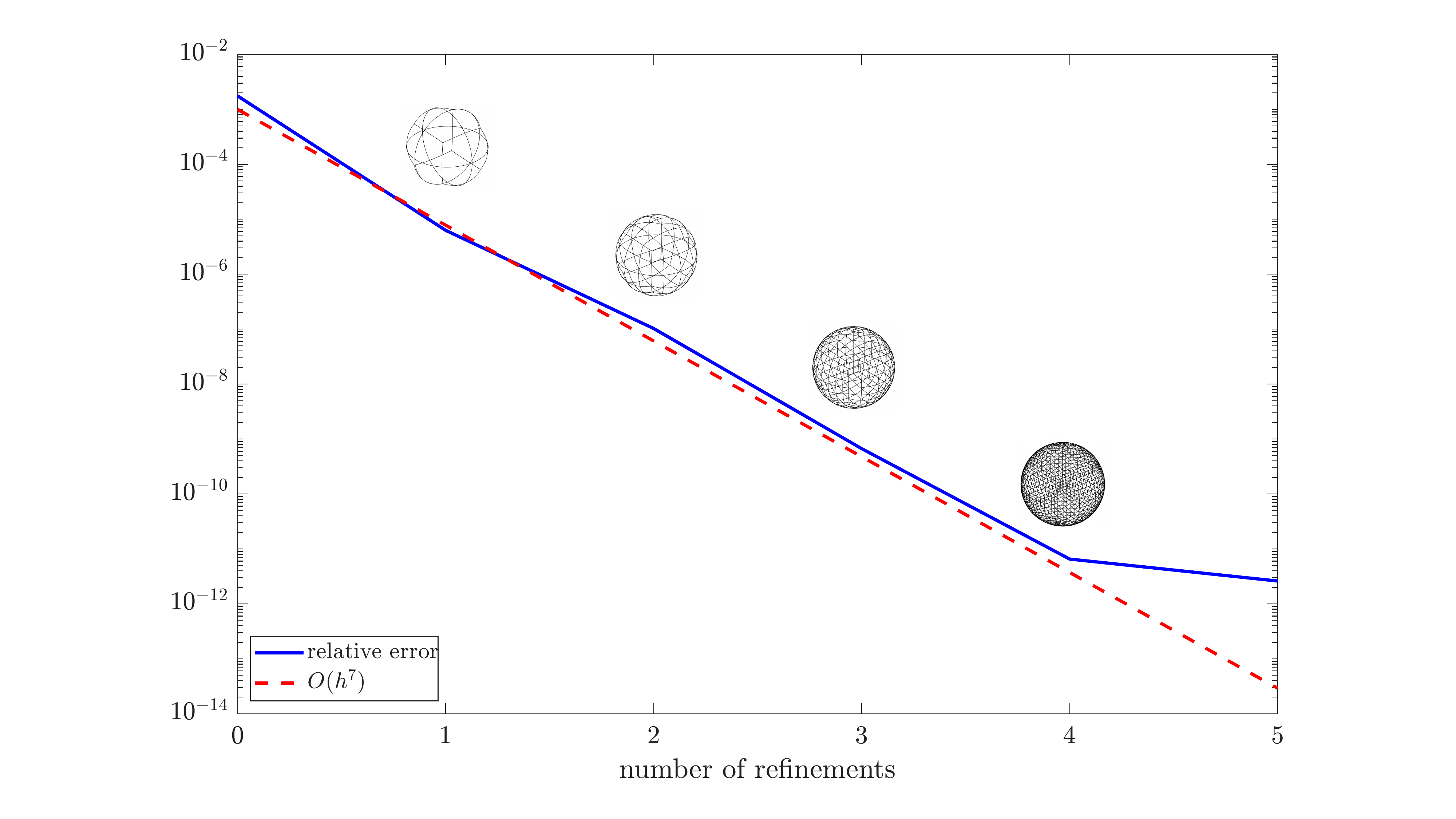}
    \caption{Convergence of our numerical scheme for the GIBC problem in the exterior of a sphere. The panel diameter $h$ halves at each refinement.}
    \label{fig:sphere_convergence}
\end{figure}

In Figure~\ref{fig:sphere_convergence}, a convergence study is given on the unit sphere. Here we use $k=0.41$ and have $c_1=-3.125(1+i)\cdot 10^{-3}$, $c_2=2.10(1+i)\cdot 10^{-4}$. Each refinement involves halving $h$, the diameter of the largest panel. A self-converged spherical harmonic solution was used as a reference. We observe approximate order $7$ convergence down to $10^{-11}$ relative error.

\begin{figure}
    \centering
    \includegraphics[width=0.6\linewidth]{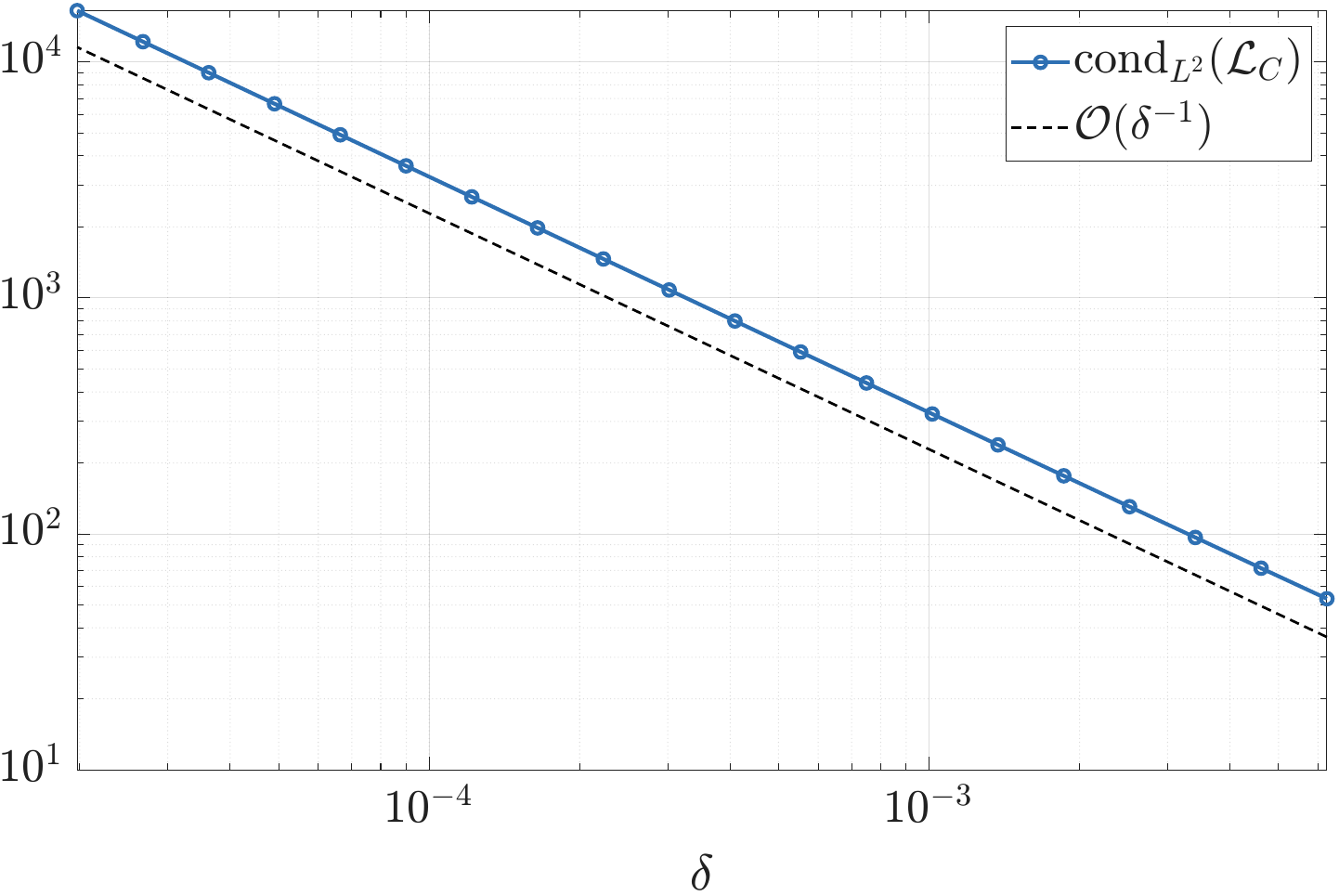}
    \caption{$L^2(\Gamma)$ condition number of $\L_C$ on the sphere, with $\delta_V=\delta_T=\delta\to0$.}
    \label{fig:cond_nukap}
\end{figure}

\begin{figure}[htbp]
    \centering
    \begin{subfigure}[b]{0.48\textwidth}
        \centering
        \includegraphics[width=\textwidth]{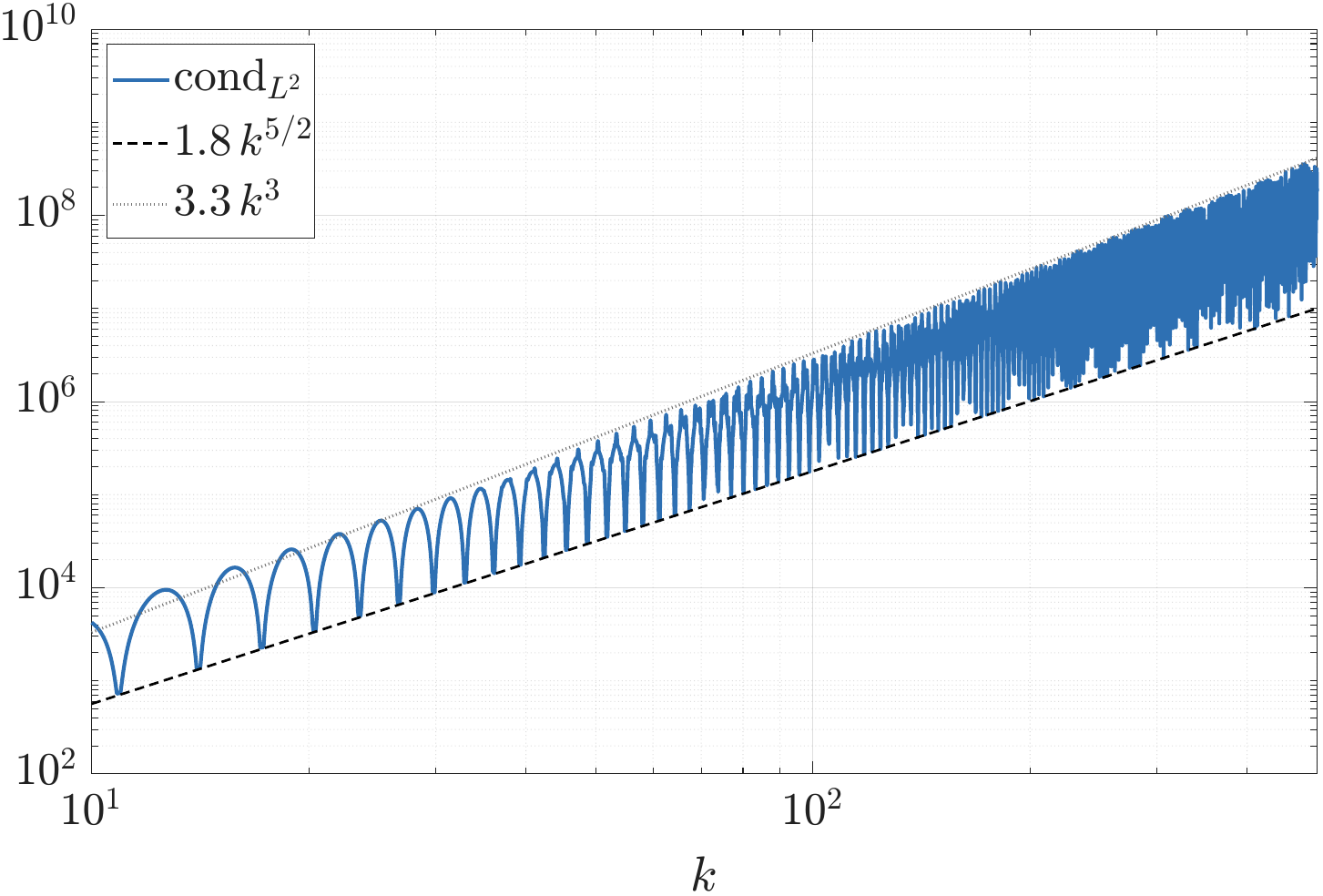}
        \caption{Laplace preconditioner.}
        \label{fig:cond_S0_i}
    \end{subfigure}
    \begin{subfigure}[b]{0.48\textwidth}
        \centering
        \includegraphics[width=\textwidth]{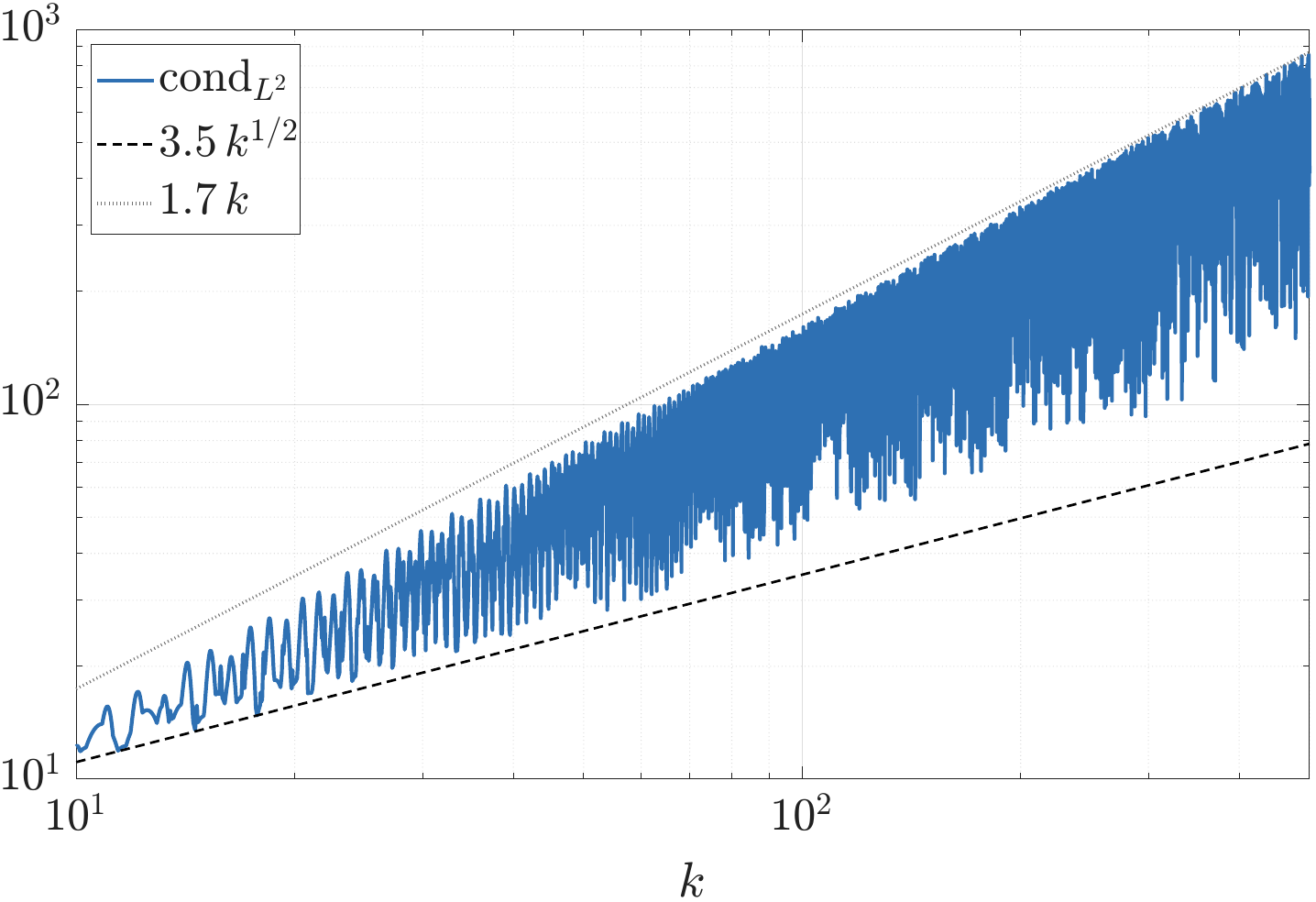}
        \caption{Modified Helmholtz preconditioner.}
        \label{fig:cond_Sik_i}
    \end{subfigure}
    \caption{$L^2$ condition numbers of the integral equation with preconditioner $\sS_0^2$ (a) and $\sS_{ik}^2$ (b) as $k\to\infty$ with $\delta=k^{-3/2}$, for $\alpha=i$.}
    \label{fig:cond_i}
\end{figure}

\begin{figure}[htbp]
    \centering
    \begin{subfigure}[b]{0.48\textwidth}
        \centering
        \includegraphics[width=\textwidth]{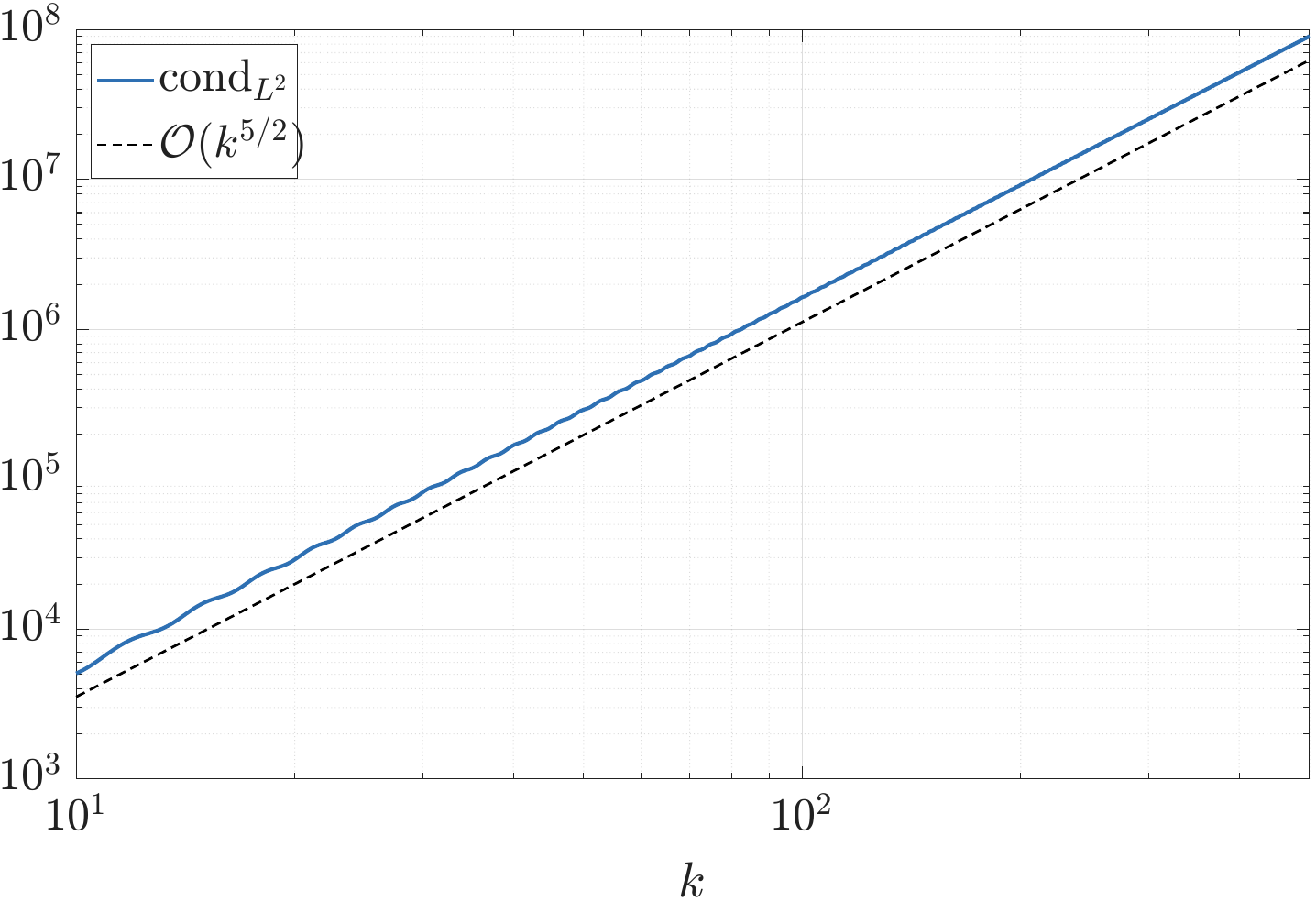}
        \caption{Laplace preconditioner.}
        \label{fig:cond_S0_idk}
    \end{subfigure}
    \begin{subfigure}[b]{0.48\textwidth}
        \centering
        \includegraphics[width=\textwidth]{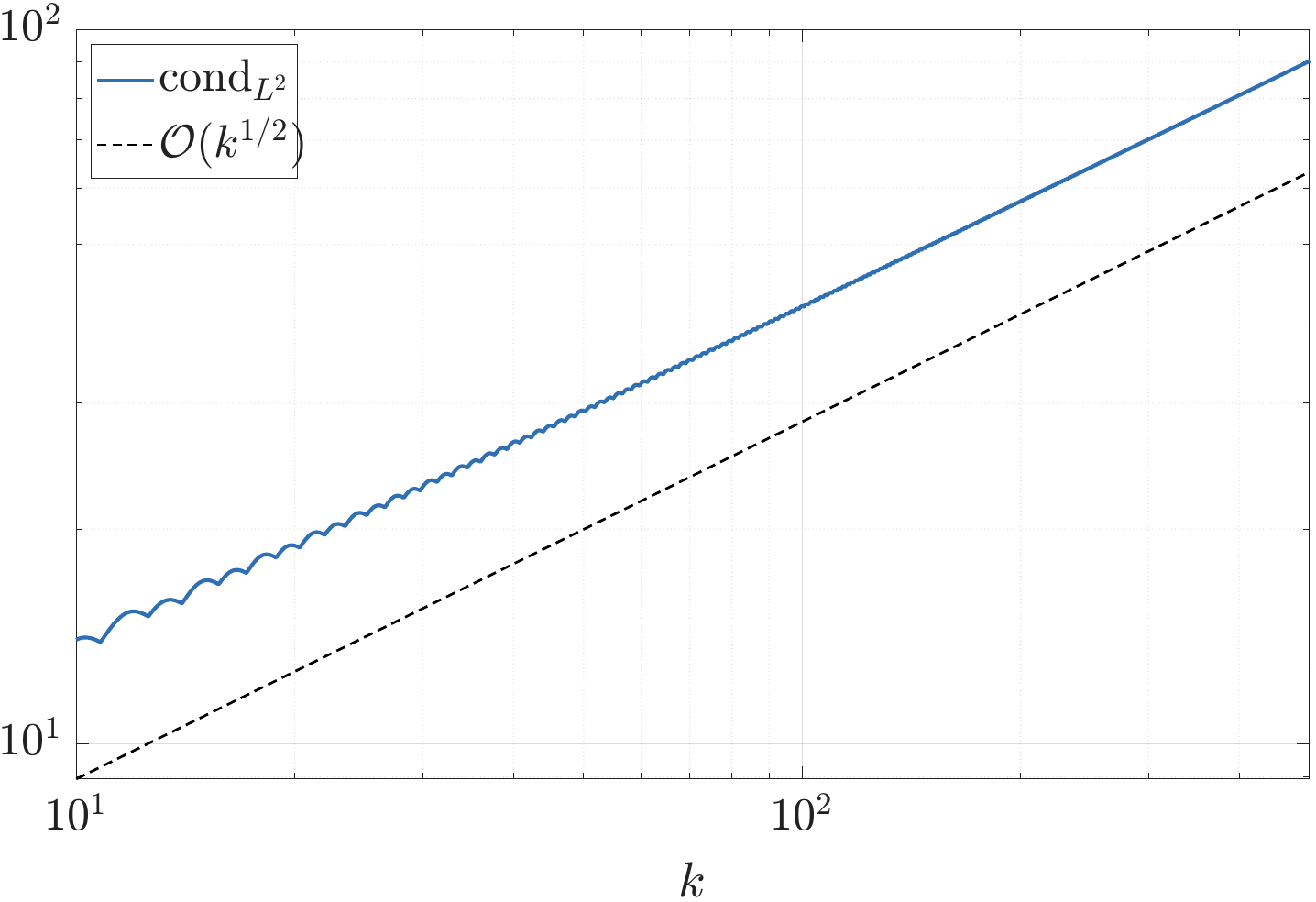}
        \caption{Modified Helmholtz preconditioner.}
        \label{fig:cond_Sik_idk}
    \end{subfigure}
    \caption{$L^2$ condition numbers of the integral equation with preconditioner $\sS_0^2$ (a) and $\sS_{ik}^2$ (b) as $k\to\infty$ with $\delta=k^{-3/2}$, for $\alpha=i/k$.}
    \label{fig:cond_idk}
\end{figure}

We test the asymptotic condition number bounds of Section~\ref{sec:abl} for the unit sphere, using spherical harmonics to
estimate the condition numbers. 
Figure \ref{fig:cond_nukap} shows the asymptotics of $\mathrm{cond}(\L_C)$ as $\delta_V=\delta_T=\delta\to0$, and $k=10$ fixed. We see that the computed condition number is close to the predicted asymptotics of $\Theta(\delta_V^{-1})$.
Figures \ref{fig:cond_i} and \ref{fig:cond_idk} show asymptotics of condition number of the integral equation as $k\to\infty$ for two different choices of precondition and for two different choices of the coefficient $\alpha$ as a function of $k$. We choose $\delta=k^{-3/2}$ so that we remain in the physically relevant regime. In this case, the asymptotics of $1/(k\delta)=k^{1/2}$ given by Theorem~\ref{thm:condLB} are a lower bound. We also note that our experiment indicates that $\mathrm{cond}(\L_C)=\mathcal{O}(k)$ when $\alpha=i$, but when $\alpha=i/k$, $\mathrm{cond}(\L_C)=\Theta(k^{1/2})$.
The latter scaling of $\alpha$ then attains, for this geometry, the best scaling possible for this system for large $k$, which has been observed in
other contexts \cite{kress1985minimizing}. As observed in \cref{sec:combinedrep}, we may obtain an SKIE using any of a variety of 
single layer operators to precondition. In \cref{fig:cond_i,fig:cond_idk}, we see that the $\sS_{ik}^2$ preconditioner yields two orders of improvement in the asymptotics
over the $\sS_0^2$ preconditioner.

\begin{figure}[htbp]
    \centering
    \begin{subfigure}[b]{0.34\textwidth}
        \centering
        \includegraphics[width=\textwidth]{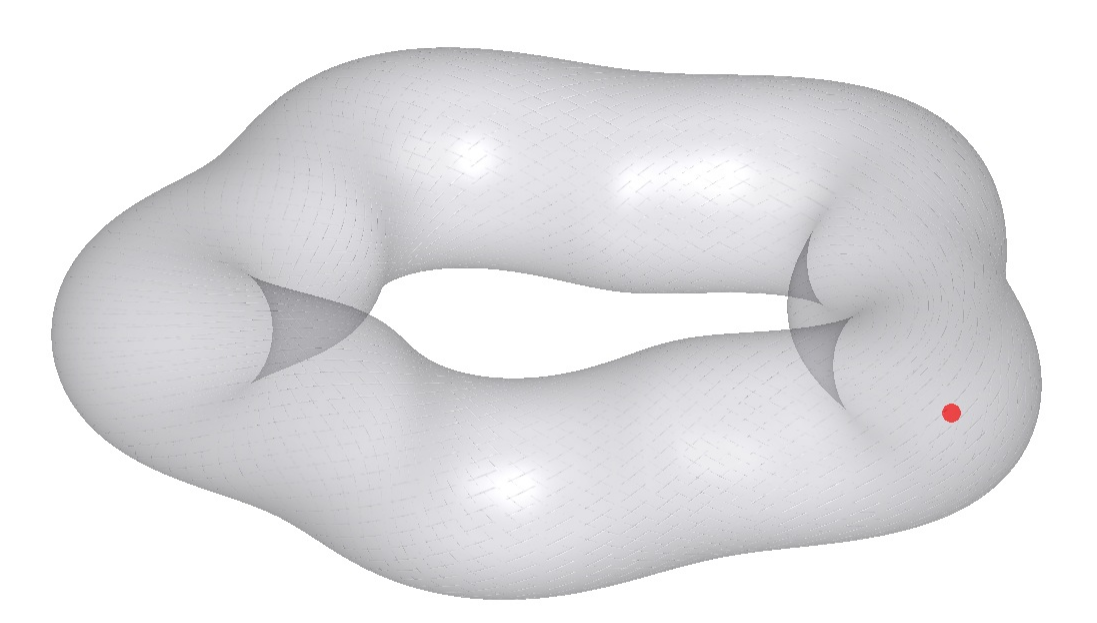}
        \caption{}
        \label{subfig:wtgeom}
    \end{subfigure}
    \begin{subfigure}[b]{0.64\textwidth}
        \centering
        \includegraphics[width=\textwidth]{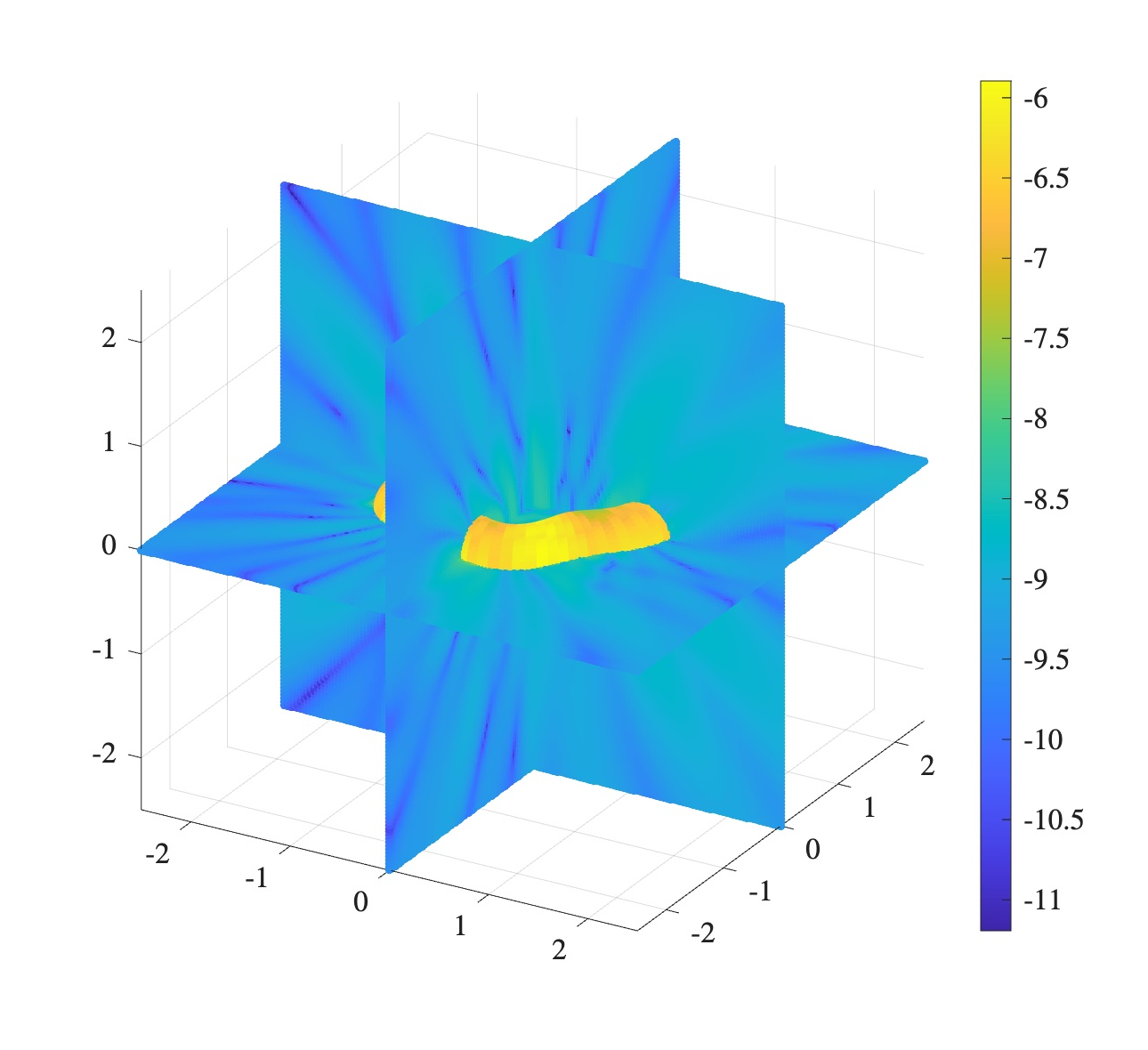}
        \caption{}
    \end{subfigure}
    \caption{(a): A ``wobbly torus'' geometry, with interior point source indicated in red. (b): On axis planes, relative error $(\log_{10})$ in an analytic solution test exterior to wobbly torus. On wobbly torus, estimated resolution of density after solve.}
    \label{fig:ast_wobbletorus}
\end{figure}

To demonstrate the geometric flexibility of the method, we provide some example calculations on non-spherical geometries. Throughout we make the discretization sufficiently fine that there are at least 15 points per wavelength and the coordinates of the surface are resolved to at least $10^{-7}$.
In Figure~\ref{fig:ast_wobbletorus}, an analytic solution test is shown for a ``wobbly torus''. In this test, the right-hand side is generated by substituting a point source $G_k(x,x_0)$ into the GIBC for $x_0\in\Omega$. Since this point source satisfies the Helmholtz equation in $\Omega^c$ and the Sommerfeld radiation condition, by uniqueness, the solution to \eqref{eq:pde} with this right-hand side is exactly $G_k(x,x_0)$. The analytic solution test measures the accuracy to which the numerical solution recovers this point source in $\Omega^c$. We use $k=15.71$ and have $c_1=-3.125(1+i)\cdot 10^{-3}$, $c_2=3.08(1+i)\cdot 10^{-1}$. Here the geometry is roughly $5$ wavelengths in diameter. We attain more than seven digits of relative accuracy using 6400 patches and 179200 nodes. This test converged in 145 GMRES iterations to tolerance $10^{-11}$.

\begin{figure}
    \centering
    \includegraphics[width=0.8\linewidth]{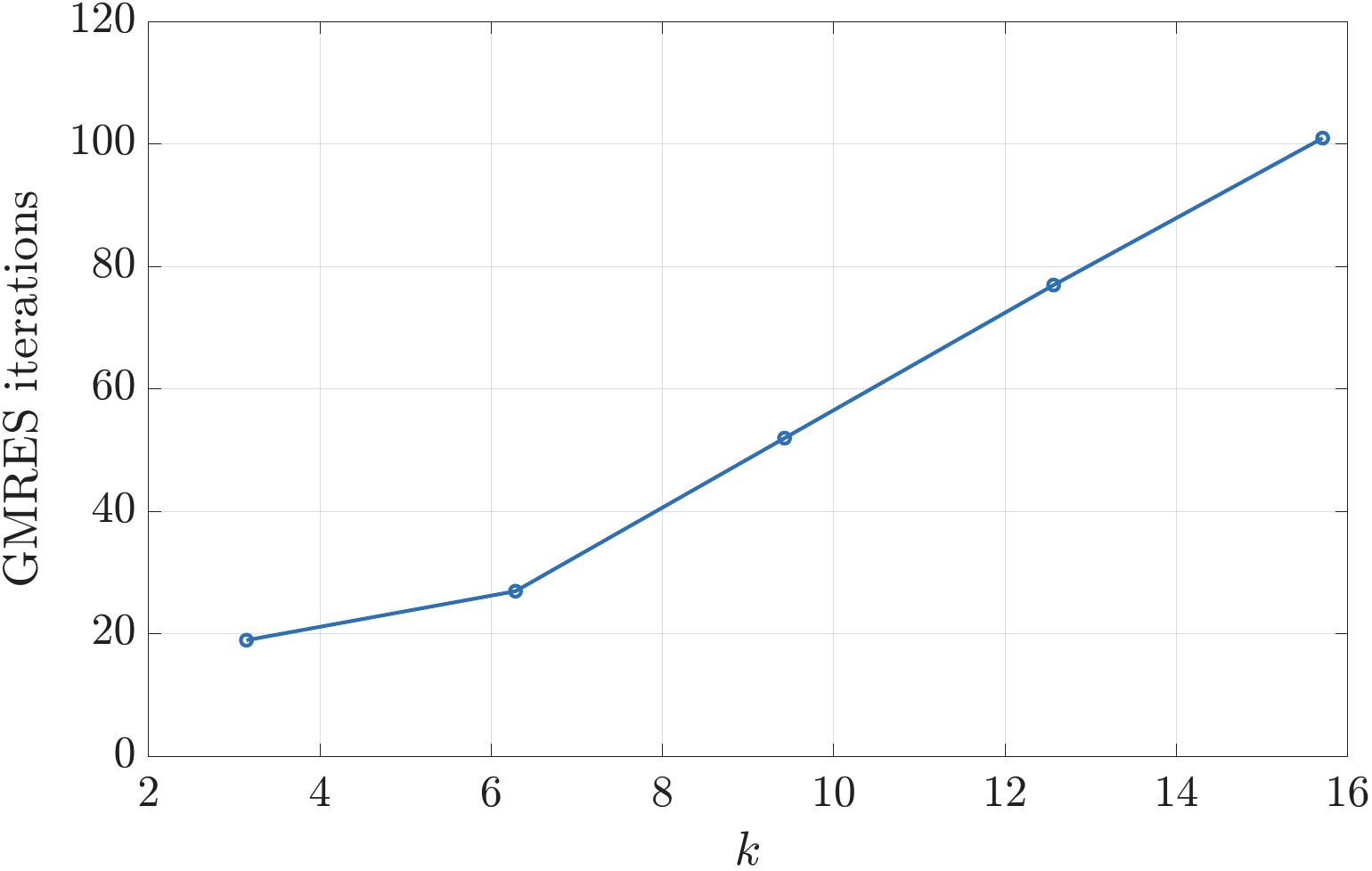}
    \caption{Iteration count vs. wave number for a plane wave solve on a wobbly torus.}
    \label{fig:wtgmres}
\end{figure}

Figure~\ref{fig:wtgmres} shows the number of GMRES iterations required to converge to tolerance 1e-6 for a plane wave scattering problem on a wobbly torus. The same discretization was used as in Figure~\ref{fig:ast_wobbletorus}. We observe that iteration count grows roughly linearly in $k$.

\begin{figure}[htbp]
    \centering
    \begin{subfigure}[b]{0.34\textwidth}
        \centering
        \includegraphics[width=\textwidth]{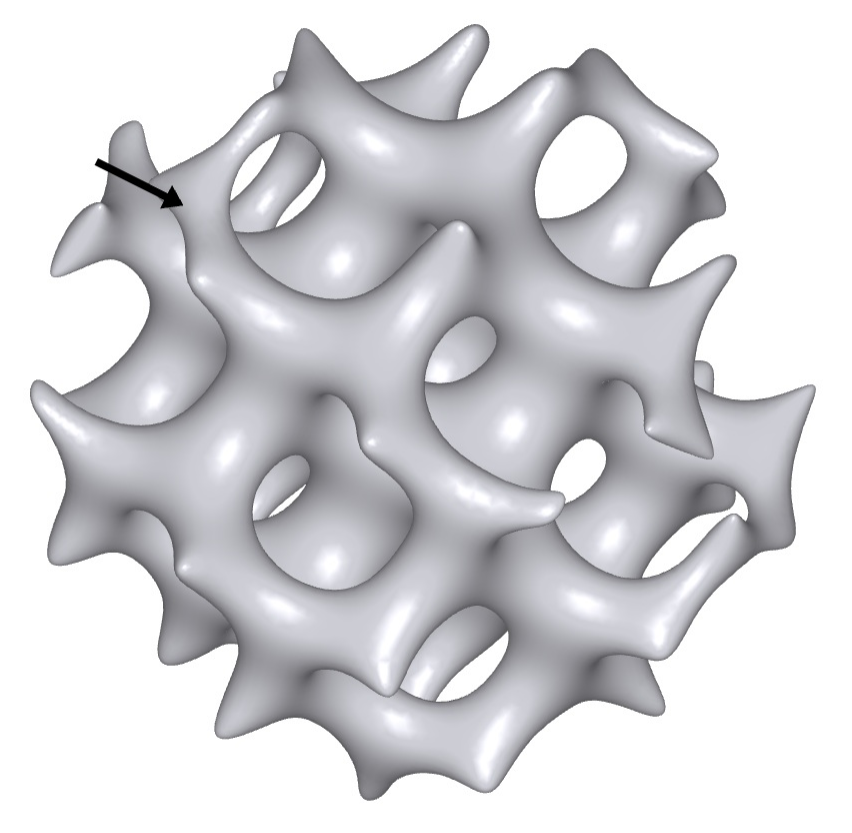}
        \caption{}
        \label{fig:gballgeom}
    \end{subfigure}
    \begin{subfigure}[b]{0.64\textwidth}
        \centering
        \includegraphics[width=\textwidth]{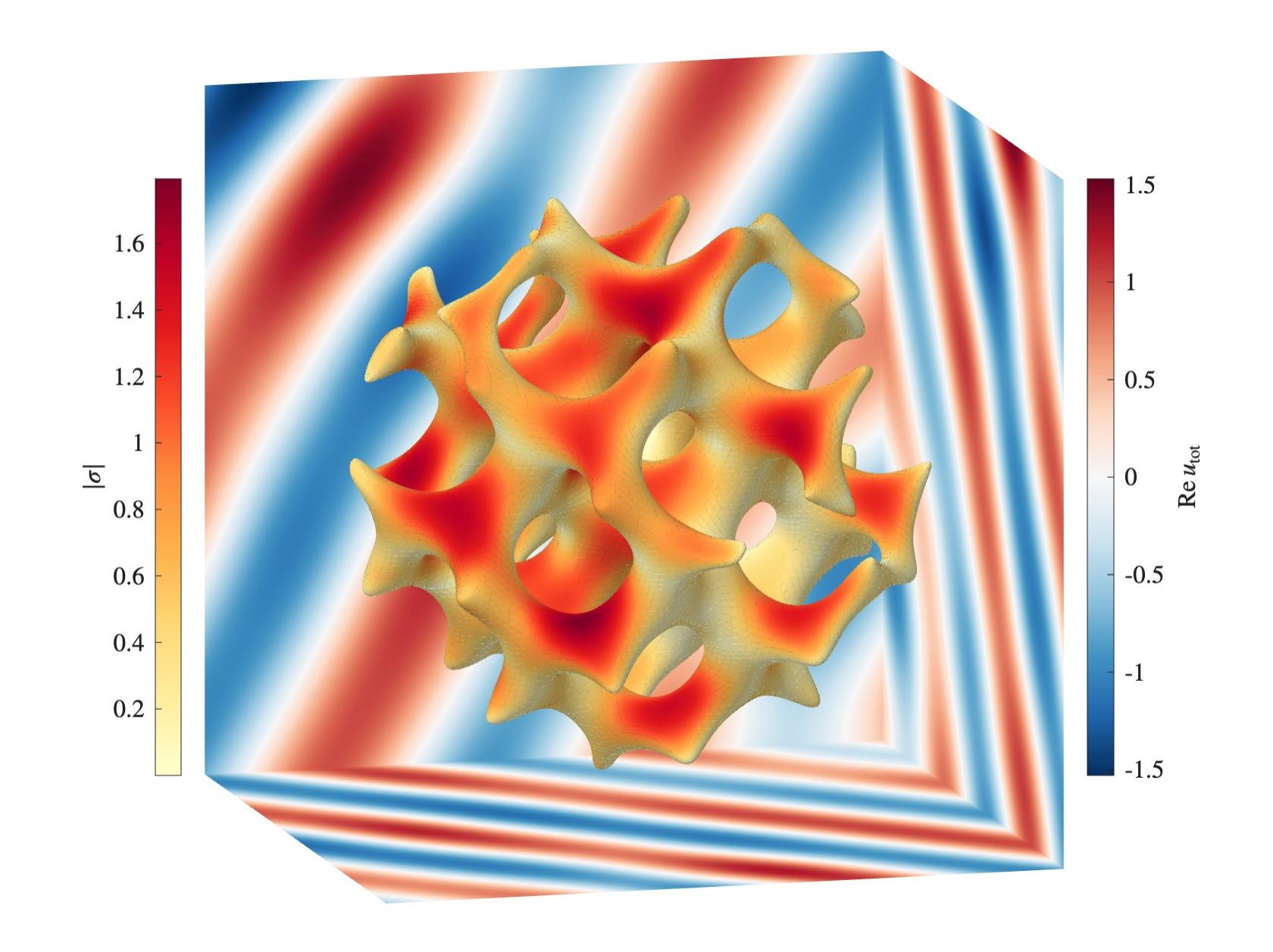}
        \caption{}
        \label{fig:gballfield}
    \end{subfigure}
    \caption{(a): A genus 19 surface, with plane wave direction indicated by the black arrow. (b): On the axis planes, the modulus of the total field. On the surface, the modulus of the density.}
    \label{fig:gball}
\end{figure}

Figure~\ref{fig:gball} shows plane wave scattering off of a genus 19 geometry that includes regions of high curvature. This geometry was constructed as an implicit surface using tools from the DistMesh package \cite{persson2004simple,perssonphd}. We take $k = 1$ and have $c_1=-3.125(1+i)\cdot 10^{-3}$, $c_2=1.25(1+i)\cdot 10^{-3}$. The geometry is roughly $2.5$ wavelengths in diameter. Here we use Vioreanu-Rokhlin nodes of degree 7. This geometry passes the analytic solution test to six digits of relative accuracy, using 62358 patches and 2245536 nodes. The scattering solve converged in 70 GMRES iterations to tolerance $10^{-6}$. We note that the iteration count here is higher than the iteration count of $27$ for the wobbly torus at $2.5$ wavelengths across ($k=2\pi$). This is to be expected, as the genus 19 geometry is far more complicated and features regions of high curvature.

\section{Conclusion}

In this work we considered the exterior Helmholtz problem with a generalized impedance boundary condition (GIBC). We used a combined representation of the single and double layer potentials. This yielded an integro-differential equation, which, upon preconditioning with the square of the modified Helmholtz single layer, gave a second-kind integral equation that is invertible for strictly positive frequencies. We demonstrated convergence and accuracy through several numerical examples, including a surface with genus 19. We derived asymptotics and performed numerical simulations for the condition number in a physically-motivated high frequency limit and a thin boundary layer limit. The formulation described here extends easily to the variable coefficient case when the coefficients are bounded away from zero. The case of vanishing coefficient and the analysis of singularities that arise there is the subject of future work.

\section*{Acknowledgments}

J.G.H. was supported in part by a Sloan Research Fellowship. This research was supported in part by grants from the NSF (DMS-2235451) and Simons Foundation (MPS-NITMB-00005320) to the NSF-Simons National Institute for Theory and Mathematics in Biology (NITMB).

\appendix

\section{Jump relations of $\lb \sD_k$}\label{sec:appA}

\begin{proof}[Proof of Lemma~\ref{lem:lbDlim}]
    Take $h_0$ sufficiently small that the map $\phi_h(y)=\phi(y,h)=y+h\nu(y)$ is a diffeomorphism on $\Gamma\times[-h_0,h_0]$. Write $\phi_h^*$ for the pullback by $\phi_h$. We define $\Delta_\Gamma^h=\phi_h^*\Delta_{\Gamma_h}(\phi_h^*)^{-1}$. The statement of the Lemma can be written as
    \begin{equation}
        \left\lVert \Delta_\Gamma^h\phi_h^*(\bD_k)_{\tosp{\Gamma}{\Gamma_h}}[\sigma]- \lb\left(\frac{\sgn(h)}{2}I+\sD_k\right)[\sigma]\right\rVert_{L^2(\Gamma)} \longrightarrow 0,
    \end{equation}
    as $h\to 0$. The left-hand side is bounded above by
    \begin{equation}\label{eq:lbD_split}
        \left\lVert (\Delta_\Gamma^h-\lb)\phi_h^*(\bD_k)_{\tosp{\Gamma}{\Gamma_h}}[\sigma] \right\rVert_{L^2(\Gamma)} + \left\lVert \lb\left( \phi_h^*(\bD_k)_{\tosp{\Gamma}{\Gamma_h}} - \left(\frac{\sgn(h)}{2}I+\sD_k\right) \right)[\sigma] \right\rVert_{L^2(\Gamma)}
    \end{equation}
    We begin with the first term. The function $\phi_h^*(\bD_k)_{\tosp{\Gamma}{\Gamma_h}}[\sigma]$ has $H^2(\Gamma)$ norm that is uniformly bounded for $h\in[-h_0,h_0]$. Thus it suffices to show that 
    \begin{equation}\label{eq:lbdiff}
        \lVert \Delta_\Gamma^h-\lb \rVert_{H^2(\Gamma)\to L^2(\Gamma)} \to 0,
    \end{equation}
    as $h\to 0$. To see this, we note that the coefficients of $\Delta_\Gamma^h$ in the local coordinates of $\Gamma$ are smooth in $h$, and thus by Taylor's theorem and compactness of $\Gamma$, \eqref{eq:lbdiff} is in fact $\mathcal{O}(h)$.

    Proceeding to the second term of \eqref{eq:lbD_split}, we note that it suffices to show that
    \begin{equation}
        \left\lVert \left( \phi_h^*(\bD_k)_{\tosp{\Gamma}{\Gamma_h}} - \left(\frac{\sgn(h)}{2}I+\sD_k\right) \right)[\sigma] \right\rVert_{H^2(\Gamma)} \to 0,
    \end{equation}
    as $h\to0$. We will prove the case $h>0$, since an identical proof gives $h<0$. Let $U$ denote $\phi(\Gamma\times(0,h_0))$, and denote the Dirichlet trace operator to $\Gamma$ from $U$ by $\gamma$. Let $u=\bD_k[\sigma]$ and $u_h=\phi_h^*(\bD_k)_{\tosp{\Gamma}{\Gamma_h}}[\sigma]$. By Corollary~6.14 of \cite{mclean_strongly_2000}, $\bD_k:H^2(\Gamma)\to H^{5/2}(U)$ is bounded. Then it is a standard consequence of the trace theorem that $u_h\to \gamma u$ in $H^2(\Gamma)$. Standard jump relations for the double layer potential then yield the claim.
\end{proof}

\section{Lower bound on the norm of $\L_C$}\label{sec:appB}

This appendix is dedicated to the proof of Lemma~\ref{lem:LCLB}. To obtain a lower bound, we start by testing against smooth functions of sufficiently small support. A few lemmata are required:
\begin{lemma}\label{lem:MkLB}
    Let $\varphi\in C^\infty(\Gamma)$ be supported in a geodesic ball of sufficiently small radius $R$. Then as $k\to\infty$,
    \begin{equation}
        \langle M_k\varphi,\varphi \rangle = \frac{\alpha}{2}\lVert \varphi\rVert^2+\mathcal{O}_\varphi\left(\frac{1+|\alpha|}{k}\right) \; ,
    \end{equation}
    where the subscript in $\mathcal{O}_\varphi$ indicates that the constant in the bound may depend on $\varphi$. 
\end{lemma}
\begin{proof}
    The first term on the right-hand side arises from the identity term in $M_k$, so it suffices to show that $|\sS_k\varphi|$ and $|\sD_k\varphi|$ are $\mathcal{O}(k^{-1})$. Fix $x\in \mathrm{supp}\,\varphi$ and note that $\mathrm{supp}\,\varphi\subset \mathcal{B}_x(2R)$, where $\mathcal{B}$ denotes a geodesic ball. Use $y(\rho)$ to denote normal coordinates on $\Gamma$ based at the point $x$. Let $g$ denote the metric tensor. We have
    \begin{equation}
        \sS_k[\varphi](x) = \int_{\mathcal{B}_x(2R)} \frac{\ev^{ik|x-y(\rho)|}}{4\pi|x-y(\rho)|}\varphi(\rho)\sqrt{g(\rho)}\,{\rm d}\rho.
    \end{equation}
    Now passing to polar coordinates,
    \begin{equation}\label{eq:Skpolar}
        \sS_k[\varphi](x) = \int_0^{2\pi}\int_0^{2R}\frac{\ev^{ik|x-y|}}{4\pi(|x-y|)/r}\varphi\sqrt{g}\,{\rm d}r\,{\rm d}\theta.
    \end{equation}
    We have suppressed $(r,\theta)$ dependence for concision. At this point we note that $\del_r|x-y|=1$ at $\rho=0$. To bound $\del_r|x-y|$ away from zero for general $\rho$, we take $R_\Gamma$ such that $\del_r|x-y|\geq1/2$ in $\mathcal{B}_x(2R_\Gamma)$, for instance. For $r<2R_\Gamma$, note that $|x-y|/r$ is smooth in $r$ and $\theta$ and bounded away from zero. Similarly,
    \begin{multline}\label{eq:Dkpolar}
        \sD_k[\varphi](x) = \int_0^{2\pi}\!\!\int_0^{2R} e^{ik|x-y|}\frac{\varphi\sqrt{g}}{4\pi(|x-y|/r)^3}\frac{\nu_y\cdot(x-y)}{r^2}\,{\rm d}r\,{\rm d}\theta \\
        -ik\int_0^{2\pi}\int_0^{2R} e^{ik|x-y|}r\frac{\varphi\sqrt{g}}{4\pi(|x-y|/r)^2}\frac{\nu_y\cdot(x-y)}{r^2}\,{\rm d}r\,{\rm d}\theta
    \end{multline}
    Note that $(\nu_y\cdot(x-y))/r^2$ is smooth in $r$ and $\theta$. The integral \eqref{eq:Skpolar} and the first term of \eqref{eq:Dkpolar} are of the form
    \begin{equation}
        \int_0^{2\pi} \int_0^{2R} \ev^{ik|x-y|}\eta\,{\rm d}r\,{\rm d}\theta,
    \end{equation}
    where $\eta=\eta(r,\theta)$ is smooth in $r$ and $\theta$ and vanishing to all orders at $r=2R$.  Integrating by parts in $r$, using that $\del_r|x-y|_{\rho=0}=1$, 
    \begin{align}
        \int_0^{2R} \ev^{ik|x-y|}\eta\,{\rm d}r &= \left.\frac{\ev^{ik|x-y|}\eta}{ik\del_r |x-y|}\right\rvert_{r=0}^{r=2R}-\frac{1}{ik}\int_0^{2R} \ev^{ik|x-y|}\del_r\frac{\eta}{\del_r|x-y|}\,{\rm d}r \\
        &=-\frac{\eta(0,\theta)}{ik}-\frac{1}{ik}\int_0^{2R} \ev^{ik|x-y|}\del_r\frac{\eta}{\del_r|x-y|}\,{\rm d}r.
    \end{align}
    The right-hand side is $\mathcal{O}(k^{-1})$. The second term of \eqref{eq:Dkpolar} is of the form
    \begin{align}
        k\int_0^{2\pi}\int_0^{2R} r\ev^{ik|x-y|}\eta\,{\rm d}r\,{\rm d}\theta,
    \end{align}
    with $\eta$ smooth in $r$ and $\theta$ and vanishing to all orders at $r=2R$. Integration by parts yields
    \begin{align}
        \int_0^{2R} r\ev^{ik|x-y|}\eta\,{\rm d}r &= \left.\frac{r\ev^{ik|x-y|}\eta}{ik\del_r |x-y|}\right\rvert_{r=0}^{r=2R}-\frac{1}{ik}\int_0^{2R} \ev^{ik|x-y|}\del_r\frac{r\eta}{\del_r|x-y|}\,{\rm d}r \\
        &=-\frac{1}{ik}\int_0^{2R} \ev^{ik|x-y|}\del_r\frac{r\eta}{\del_r|x-y|}\,{\rm d}r.
    \end{align}
    Integrating by parts again,
    \begin{align}
        -\frac{1}{ik}\int_0^{2R} \ev^{ik|x-y|}\del_r\frac{r\eta}{\del_r|x-y|}\,{\rm d}r &= \frac{1}{k^2}\left.\frac{\ev^{ik|x-y|}}{\del_r|x-y|}\del_r\frac{r\eta}{\del_r|x-y|}\right\rvert_{r=0}^{r=2R}\\
        &\qquad-\frac{1}{k^2}\int_0^{2R} \ev^{ik|x-y|}\del_r\frac{1}{\del_r|x-y|}\del_r\frac{r\eta}{\del_r|x-y|}\,{\rm d}r.
    \end{align}
    The right-hand side is $\mathcal{O}(k^{-2})$. Combining this with the pre-factor of $k$ yields that, altogether, $| \sS_k\varphi|$ and $|\sD_k\varphi|$ are $\mathcal{O}(k^{-1})$ pointwise.
\end{proof}
\begin{lemma}\label{lem:SkQform}
    For $\varphi$ as above, as $k\to\infty$,
    \begin{equation}\label{eq:SkQform}
        S_k\varphi = \frac{i}{2k}\varphi+\mathcal{O}_\varphi\left(\frac{1}{k^2}\right).
    \end{equation}
\end{lemma}
\begin{proof}
    In the proof of the previous lemma we had
    \begin{equation}
        S_k[\varphi](x) = \int_0^{2\pi}\left(-\frac{\eta(0,\theta)}{ik}-\frac{1}{ik}\int_0^{2R} \ev^{ik|x-y|}\del_r\frac{\eta}{\del_r|x-y|}\,{\rm d}r\right)\,{\rm d}\theta,
    \end{equation}
    where
    \begin{equation}
        \eta = \frac{\varphi\sqrt{g}}{4\pi(|x-y|)/r}.
    \end{equation}
    At $r=0$, $\sqrt{g}=1$ and $|x-y|/r=1$, so we have
    \begin{equation}
        S_k[\varphi](x) = \frac{i}{2k}\varphi(x)-\frac{1}{ik}\int_0^{2\pi}\int_0^{2R} \ev^{ik|x-y|}\del_r\frac{\eta}{\del_r|x-y|}\,{\rm d}r\,{\rm d}\theta.
    \end{equation}
    Integrating by parts in $r$, the latter term is seen to be $\mathcal{O}(k^{-2})$.
\end{proof}
\begin{lemma}\label{lem:Sik-2}
    For all $\varphi\in H^2(\Gamma)$, as $k\to\infty$,
    \begin{equation}
        \lVert S_{ik}^{-2}\varphi \rVert_{L^2(\Gamma)} = \mathcal{O}_\varphi(k^2).
    \end{equation}
\end{lemma}
\begin{proof}
    Let $H^m_{k^{-1}}(\Gamma)$ denote the Sobolev space with semiclassical parameter $k^{-1}$. Take any $k_0>0$. We have that $S_{ik}=k^{-1}\tilde{S}$ where $\tilde{S}^{-1}:H^{m+1}_{k^{-1}}(\Gamma)\to H^m_{k^{-1}}(\Gamma)$ is bounded uniformly in $k\geq k_0$ (see, for example, the proof of Lemma~4.8 in \cite{galkowski_high-frequency_2022}). The embedding $H^m(\Gamma)\hookrightarrow H^m_{k^{-1}}(\Gamma)$ is bounded uniformly in $k\geq k_0$. Thus
    \begin{equation}
        \lVert S_{ik}^{-2}\varphi \rVert_{L^2(\Gamma)} = k^2 \lVert \tilde{S}^{-2}\varphi \rVert_{L^2(\Gamma)} \leq Ck^2\lVert\varphi\rVert_{H^2_{k^{-1}}(\Gamma)} \leq Ck^2 \lVert\varphi\rVert_{H^2(\Gamma)}.
    \end{equation}
\end{proof}
\begin{lemma}\label{lem:Nkbd}
    For $\varphi$ as above, as $k\to\infty$,
    \begin{equation}
        \langle N_k\varphi,\varphi \rangle = \frac{i\alpha k-1}{2}\lVert \varphi\rVert^2+\mathcal{O}_\varphi(k^{-1}+|\alpha|).
    \end{equation}
\end{lemma}
\begin{proof}
    An identical proof strategy to that used in the previous lemma gives $|S_k'\varphi|=\mathcal{O}(k^{-1})$ pointwise. To obtain a bound on $\langle D_k'\varphi,\varphi \rangle$, we use Theorem~9.15 in \cite{mclean_strongly_2000}, which says that
    \begin{equation}
        \langle \sD_k'\varphi,\varphi\rangle = k^2\langle \sS_k[\nu\varphi],\nu\varphi\rangle-\langle \sS_k[\nu\times\nabla_\Gamma \varphi],\nu\times\nabla_\Gamma\varphi \rangle.
    \end{equation}
    Applying Lemma~\ref{lem:SkQform}, we get
    \begin{align}
        \langle \sD_k'\varphi,\varphi\rangle &= \left(\frac{ik}{2}\lVert \nu\varphi\rVert_{L^2(\Gamma;\mathbb{C}^3)}^2+\mathcal{O}_\varphi(1)\right)-\left(\frac{i}{2k}\lVert \nu\times\nabla_\Gamma \varphi\rVert_{L^2(\Gamma;\mathbb{C}^3)}^2+\mathcal{O}_\varphi(k^{-2})\right) \\
        &= \frac{ik}{2}\lVert\varphi\rVert^2+\mathcal{O}_\varphi(1).
    \end{align}
    Hence
    \begin{align}
        \langle N_k\varphi,\varphi\rangle &= -\frac{1}{2}\lVert\varphi\rVert^2+\langle \sS_k'\varphi,\varphi\rangle + \alpha\langle \sD_k'\varphi,\varphi\rangle \\
        &= -\frac{1}{2}\lVert\varphi\rVert^2 + \mathcal{O}_\varphi(k^{-1}) + \frac{i\alpha k}{2}\lVert\varphi\rVert^2+\alpha\mathcal{O}_\varphi(1).
    \end{align}
\end{proof}
We are now ready to provide a lower bound on $\lVert \L_C\rVert$.
\begin{proof}[Proof of Lemma~\ref{lem:LCLB}]
    We start by writing
    \begin{align}
        \lVert \L_C\rVert &\geq \frac{|\langle \L_C\varphi, \sS_{ik}^{-2}\varphi\rangle|}{\lVert \varphi\rVert\lVert \sS_{ik}^{-2}\varphi\rVert} \\
        &\geq \frac{1}{\lVert\varphi\rVert\lVert\sS_{ik}^{-2}\varphi\rVert} \Big(|\langle N_k\varphi,\varphi\rangle| - \left\lvert c_1\left\langle \lb M_k\varphi,\varphi\right\rangle\right\rvert - \left\lvert c_2\left\langle M_k\varphi,\varphi\right\rangle\right\rvert \Big)
    \end{align}
    By Lemma~\ref{lem:Nkbd},
    \begin{equation}
        |\langle N_k\varphi,\varphi\rangle| \geq \frac{|i\alpha k-1|}{2}\lVert\varphi\rVert^2-C_{\Gamma,\varphi}(k^{-1}+|\alpha|).
    \end{equation}
    By Lemma~\ref{lem:MkLB},
    \begin{equation}
        |c_2\langle M_k\varphi,\varphi\rangle| \leq |c_2|\left(\frac{|\alpha|}{2}\lVert\varphi\rVert^2+\frac{C_{\Gamma,\varphi}(1+|\alpha|)}{k}\right).
    \end{equation}
    It remains to bound the $c_1$ term. We use the following facts from \cite{han_sharp_2015},
    \begin{align}
        \lVert S_k\rVert &= \mathcal{O}(k^{-1/2}\log k), \\
        \lVert D_k\rVert &= \mathcal{O}(k^{1/4}\log k).
    \end{align}
    Using this we obtain
    \begin{equation}\label{eq:MkUB}
        \lVert M_k\rVert = \mathcal{O}\big(k^{-1/2}\log k + |\alpha|k^{1/4}\log k\big).
    \end{equation}
    Hence
    \begin{equation}
        \left\lvert c_1\left\langle \lb M_k\varphi,\varphi\right\rangle\right\rvert \leq C|c_1|\big(k^{-1/2}\log k + |\alpha|k^{1/4}\log k\big)\lVert \varphi\rVert\lVert \lb\varphi\rVert.
    \end{equation}
    Putting this all together, we obtain
    \begin{multline}
        \lVert \L_C\rVert \geq \frac{1}{\lVert \varphi\rVert \lVert \sS_{ik}^{-2}\varphi\rVert} \Bigg( \frac{|i\alpha k-1|}{2}\lVert\varphi\rVert^2-C_1(k^{-1}+|\alpha|) \\
        - C_2|c_1|\big(k^{-1/2}\log k + |\alpha|k^{1/4}\log k\big)\lVert\varphi\rVert\lVert\lb\varphi\rVert - |c_2|\left(\frac{|\alpha|}{2}\lVert\varphi\rVert^2+\frac{C_{\Gamma,\varphi}}{k}\right) \Bigg),
    \end{multline}
    where $C_1$ and $C_2$ depend on $\Gamma$ and $\varphi$. We now note that
    \begin{equation}
        |i\alpha k-1|^2\geq \frac{1}{2}(1+k|\alpha|)^2.
    \end{equation}
    Dividing each of the latter terms by $|i\alpha k-1|$, we find that
    \begin{align}
        \frac{C_1(k^{-1}+|\alpha|)}{|i\alpha k-1|} &= \mathcal{O}(k^{-1}),\label{eq:LCremT1}  \\
        \frac{C_2|c_1|\big(k^{-1/2}\log k + |\alpha|k^{1/4}\log k\big)}{|i\alpha k-1|} &= \mathcal{O}(\delta_V k^{-1/2}\log k),\label{eq:LCremT2} \\
        |c_2|\left(\frac{|\alpha|}{2}\lVert\varphi\rVert^2+\frac{C_{\Gamma,\varphi}}{k}\right)\frac{1}{|i\alpha k-1|} &= \mathcal{O}(k\delta_T). \label{eq:LCremT3} 
    \end{align}
    The asymptotics of \eqref{eq:LCremT1} and \eqref{eq:LCremT3} dominate \eqref{eq:LCremT2}, giving the desired form for the remainder. Combining this with Lemma~\ref{lem:Sik-2}, we obtain the claim.
\end{proof}

\bibliographystyle{unsrtnat}
\bibliography{abl} 
\end{document}